\documentclass[11pt]{article}
\usepackage{amsmath,amsthm,amssymb,mathtools,bm,mathrsfs,microtype}
\usepackage{graphicx}
\usepackage{enumitem}
\usepackage{stmaryrd}
\usepackage{aop_like_compact} 
\usepackage[colorlinks,citecolor=blue,linkcolor=blue,urlcolor=blue]{hyperref}
\theoremstyle{plain}
\newtheorem{theorem}{Theorem}[section]
\newtheorem{lemma}[theorem]{Lemma}
\newtheorem{prop}[theorem]{Proposition}
\newtheorem{coro}[theorem]{Corollary}
\theoremstyle{definition}

\newtheorem*{remark}{Remark}

\newtheorem*{condition}{Condition}
\numberwithin{equation}{section}

\DeclareMathOperator{\dive}{div}
\DeclareMathOperator{\Span}{span}
\DeclareMathOperator{\curl}{curl}
\DeclareMathOperator{\lip}{Lip}
\DeclareMathOperator{\var}{var}
\DeclareMathOperator{\cov}{Cov}
\DeclareMathOperator{\loc}{loc}
\DeclareMathOperator{\supp}{supp}

\DeclareMathOperator{\rec}{rec}
\DeclareMathOperator{\sq}{sq}

\DeclareMathOperator{\ran}{Ran}
\DeclareMathOperator*{\argmin}{arg\,min}

\newcommand{\ssum}{\mathop{\textstyle\sum}\nolimits}

\newcommand{\fa}{{\mathfrak a}}
\newcommand{\fq}{{\mathfrak q}}
\newcommand{\pp}{{\mathfrak p}}
\newcommand{\PPPPP}{{\mathfrak P}}

\newcommand{\rr}{\mathfrak{r}}
\newcommand{\fd}{{\mathfrak d}}

\newcommand{\fm}{{\mathfrak m}}

\newcommand{\XXX}{{\mathfrak X}}
\newcommand{\fu}{{\mathfrak u}}
\newcommand{\fv}{{\mathfrak v}}

\newcommand{\ff}{{\mathfrak f}}

\newcommand{\FJ}{{\mathfrak J}}

\newcommand{\fw}{{\mathfrak w}}

\newcommand{\fc}{{\mathfrak c}}

\newcommand{\fb}{{\mathfrak b}}
\newcommand{\fe}{{\mathfrak e}}

\newcommand{\E}{{\mathbb E}}

\newcommand{\T}{{\mathbb T}}

\newcommand{\I}{{\mathbb I}}

\newcommand{\R}{{\mathbb R}}
\newcommand{\Z}{{\mathbb Z}}
\newcommand{\QQ}{{\mathbb Q}}
\newcommand{\PP}{{\mathbb P}}

\newcommand{\PPPP}{{\mathcal P}}
\newcommand{\LL}{{\mathcal L}}
\newcommand{\WW}{{\mathcal W}}
\newcommand{\JJ}{{\mathcal J}}
\newcommand{\EE}{{\mathcal E}}
\newcommand{\FF}{{\mathcal F}}

\newcommand{\ZZ}{{\mathcal Z}}

\newcommand{\OO}{\mathcal{O}}
\newcommand{\RR}{{\mathcal R}}
\newcommand{\CC}{{\mathcal C}}
\newcommand{\DDD}{{\mathcal D}}
\newcommand{\NN}{{\mathcal N}}
\newcommand{\KK}{{\mathcal K}}
\newcommand{\MM}{{\mathcal M}}

\newcommand{\II}{{\mathcal I}}
\newcommand{\XX}{{\mathcal X}}
\newcommand{\YYY}{{\mathcal Y}}

\newcommand{\TT}{{\mathcal T}}

\newcommand{\GG}{{\mathcal G}}
\newcommand{\BB}{{\mathcal B}}
\newcommand{\A}{{\mathcal A}}

\newcommand{\ddd}{{\mathrm d}}

\newcommand{\bfX}{{\bm X}}
\newcommand{\bfx}{{\bm x}}
\newcommand{\bfH}{{\bm H}}
\newcommand{\bfB}{{\bm B}}
\newcommand{\bfF}{{\bm F}}
\newcommand{\bfp}{{\bm p}}

\newcommand*\mcap{\mathbin{\mathpalette\mcapinn\relax}}
\newcommand*\mcapinn[2]{\vcenter{\hbox{$\mathsurround=0pt
    \ifx\displaystyle#1\textstyle\else#1\fi\bigcap$}}}

\newcommand*\mcup{\mathbin{\mathpalette\mcupinn\relax}}
\newcommand*\mcupinn[2]{\vcenter{\hbox{$\mathsurround=0pt
    \ifx\displaystyle#1\textstyle\else#1\fi\bigcup$}}}

\title{Exponential mixing for the 2D Navier--Stokes equation in a bounded domain with localized degenerate noise}

\begin{aug}
\author[A]{\fnms{Meng}~\snm{Zhao}\ead[label=e1]{mzhao1009@gmail.com}}

\address[A]{Department of Mathematics, CY Cergy Paris University, CNRS~UMR~8088\printead[presep={,\ }]{e1}}

\end{aug}

\date{}

\begin{document}
\maketitle
\begin{abstract}
We study the long-time behavior of the 2D stochastic Navier--Stokes equation in a smooth bounded domain with no-slip boundary conditions. The equation is driven by a class of unbounded noises which includes the classical white-in-time noise as a special case. For any prescribed open subset of the domain, we construct $33$ smooth divergence-free vector fields supported in this subset, and establish exponential mixing in the dual Lipschitz metric, provided that the noise acts along these directions. The proof combines two main ingredients. The first is an extension of the controllability approach developed by Kuksin, Nersesyan, and Shirikyan \cite{KNS20} to the unbounded noise. The second is a multiplication identity for the symmetrized convection operator, which enables us to construct localized vector fields satisfying a local saturation condition.


\end{abstract}

\tableofcontents
\section{Introduction}
Since the 1990s, there has been substantial progress in the ergodic theory of stochastic dissipative PDEs. The 2D Navier--Stokes (NS, for short) equation has played a central role, due to its importance in fluid dynamics and mathematical turbulence. Foundational contributions include \cite{FM95, EMS01, BKL02, KS02, HM06, HM08}; comprehensive accounts and further references can be found in the monograph \cite{KS12} and the surveys \cite{KS17, D13}. 

An important problem in this area concerns the mixing properties of the NS equation with degenerate noise. A breakthrough was made by Hairer and Mattingly \cite{HM06,HM08}, who established unique ergodicity and exponential mixing for the NS equation on $\T^2$ with four-dimensional white-in-time noise. Kuksin, Nersesyan, and Shirikyan subsequently obtained an analogous result for bounded four-dimensional noise via a controllability approach; see \cite{KNS20,KNS20b}. In both cases, the noise can act on the same set of Fourier modes. However, in a bounded domain, the Stokes eigenfunctions do not generally possess an explicit formula. Therefore, the Fourier calculations used in \cite{HM06,HM08,KNS20} are no longer directly applicable. A further difficulty arises when the driving noise is localized in physical space, since these eigenfunctions are real analytic and thus cannot be supported in a proper open subset. 

\subsection{The main result}
The main goal of this paper is twofold. First, we address the aforementioned difficulties. Second, we extend the controllability approach developed by Kuksin, Nersesyan, and Shirikyan to the case of unbounded noise, providing a proof of exponential mixing without Malliavin calculus and thereby further demonstrating the intrinsic connection between the controllability of deterministic PDEs and the ergodic properties of their stochastic counterparts. To be precise, we consider the following stochastic NS equation
    \begin{align}\label{Intro1}
        \begin{cases}
            \partial_t u+(u\cdot \nabla )u+\nabla p-\nu\Delta u=\zeta,\qquad x\in D,\\ \dive u=0,\\
            u|_{t=0}=u_0,\qquad u|_{\partial D}=0,
        \end{cases}
    \end{align}
    where $D\subset \R^2$ is a smooth bounded domain, $u$ is the velocity, $p$ is the pressure, $\nu>0$ denotes the kinematic viscosity, and the initial data $u_0$ belongs to the space
    \begin{align}
    \label{Intro7}L^2_\sigma:=\{u\in L^2| \dive u=0, (u\cdot n)|_{\partial D}=0\}
    \end{align}
    endowed with the usual $L^2$-norm $\|\cdot\|$ and inner product $\langle\cdot,\cdot\rangle$. The driving noise $\zeta$ is a random process of the form
\begin{align}\label{Intro3}
    \zeta(t,x):=\ssum_{j=1}^N b_je_j(x)\beta_j(t),
\end{align}
where $\{b_j\}_{j=1}^N$ are non-zero real numbers and $\{e_j\}^N_{j=1}$ are spatial profiles to be specified later; see Section \ref{applicationI}. The processes $\beta_1,\ldots,\beta_N$ are independent copies of a random process $\beta$ satisfying the following condition.
\begin{condition}[Karhunen–Loève-type decomposability]
    The restrictions $\{\beta(n+\cdot)|_{(0,1)}\}_{n\ge0}$ are independent copies of
    \begin{align}
        \label{Intro4}\beta_*(t):=\ssum_{k=1}^\infty\xi_k (\II^{l}h_k)(t),\qquad t\in(0,1),
    \end{align}
    where $l\ge0 $ is an integer, 
    \begin{align}
        \label{Intro4-1}h_k(t):=\sqrt{2}\cos\left(\left(k-\frac{1}{2}\right)\pi t\right),\qquad \II h(t):=\int_0^t h(s)\ddd s,
    \end{align}
    and $\{\xi_k\}_{k\ge 1}$ are independent scalar random coefficients, which, together with their density functions $\rho_k$ satisfy
    \begin{align}
        \label{Intro5}
        \sup_{k\ge 1}\E e^{c_0|\xi_k|^2}<\infty,\qquad \E \xi_k=0,\qquad \forall k\ge 1
    \end{align}
    for some constant $c_0>0$ and 
    \begin{align}
        \label{Intro6}
        \sup_{k\ge 1}\|\rho_k\|_\infty<\infty,\qquad \rho_k\in C^1(\R),\qquad \rho_k(0)>0, \qquad\forall k\ge 1.
    \end{align}
    Here, $\|\cdot\|_\infty$ denotes the usual $L^\infty$-norm.
\end{condition}
\begin{remark}
    We make a few comments on the condition. The random variables $\{\xi_k\}_{k\ge 1}$ need not be identically distributed. For $l\ge 1$, the series on the right-hand side of \eqref{Intro4} converges almost surely in $C([0,1];\R)$, and the limit has $C^{l-1}$ paths. For $l=0$, $\zeta$ is a distribution-valued process. In particular, if $l=0$ and $\xi_k\sim N(0,1)$ for all $k\ge 1$, then \eqref{Intro4} is the classical Karhunen–Loève expansion, and $\zeta(\cdot)$ is therefore a white-in-time noise.
\end{remark}

The main result of the paper is presented below.
\begin{theorem}\label{theorem_ns} For any non-empty open subset $\OO$ of $D$, there exist $33$ vector fields
\[e_j\in C_c^\infty(\OO;\R^2)\mcap L^2_\sigma,\qquad \forall 1\le j\le 33\]
such that for any noise $\zeta$ satisfying \eqref{Intro3}--\eqref{Intro6} with $N=33$ and arbitrary non-zero coefficients $b_1,\ldots,b_{33}$, the following statements hold.
\begin{enumerate}
    \item There is a unique invariant measure $\mu$ for the discrete process $\{u(n)\}_{n\ge 0}$ associated with \eqref{Intro1}, which satisfies $\langle e^{c\|\cdot\|^2},\mu\rangle<\infty$ for some constant $c>0$.
    \item Let $\{u(t;\mu)\}_{t\ge 0}$ denote the solution with the initial data $u(0;\mu)\sim\mu$ independent of the noises $\{\eta_n\}_{n\ge 1}$. Then, it is statistically $1$-periodic, namely, 
    \[\DDD(\{u(t;\mu)\}_{t\ge0})=\DDD(\{u(t+1;\mu)\}_{t\ge0}).\]
    Moreover, there is a positive constant $\kappa$ such that 
    \begin{align}
        \label{Intro8}\|\DDD(u(t))-\DDD(u(t;\mu))\|^*_{\lip(L^2_\sigma)}\lesssim e^{-\kappa t}(1+\|u_0\|^2),\qquad\forall t\ge 0.
    \end{align}
    Here, $\|\cdot\|^*_{\lip(L^2_\sigma)}$ denotes the dual Lipschitz metric defined in \eqref{notation1}.
    \item In particular, if $l=0$ and $\xi_k\sim N(0,1)$ for all $k\ge 1$ in \eqref{Intro4}, then 
    \begin{align}
        \label{Intro9}\|\DDD(u(t))-\mu\|^*_{\lip(L^2_\sigma)}\lesssim e^{-\kappa t}(1+\|u_0\|^2),\qquad\forall t\ge 0,
    \end{align}
    and $\mu$ is the unique invariant measure for \eqref{Intro1}.
\end{enumerate}
\end{theorem}

\subsection{Literature review}
In addition to the aforementioned results, we mention two works on exponential mixing for the 2D NS equation with localized noise. In \cite{Shi15}, Shirikyan established exponential mixing for the 2D NS equation in a bounded domain with no-slip boundary conditions and bounded noise which is localized in both space and time. Very recently, Liu, Xiang, and Zhang \cite{LXZ26} studied the case of Navier-slip boundary conditions, where the noise is a stationary solution of a stochastic heat equation on a subdomain.

Recent progress has also been made on the exponential mixing for other stochastic PDEs driven by degenerate white-in-time noise which is not spatially localized. Liu and Lu \cite{LL26} established exponential mixing for the 3D damped cubic wave equation. Later, Liu, Lu, and Shi \cite{LLS26} proved polynomial mixing for the 3D damped cubic nonlinear Schr\"odinger equation, while Lin, Liu, and Lu \cite{LLL26} obtained exponential mixing for the 3D primitive equations. These works are based on asymptotic coupling techniques combined with Malliavin calculus.

The mixing properties for stochastic dissipative PDEs with spatially localized degenerate noise are closely related to the controllability of their deterministic counterparts by means of localized degenerate controls. In the pioneering work \cite{AS05}, Agrachev and Sarychev proved global approximate controllability for the 2D NS equation on $\mathbb T^2$ using finite-dimensional controls which are not spatially localized. Their approach exploits the quadratic nonlinearity to generate new control directions. An important step towards spatial localization was taken by Nersesyan and Rissel \cite{NR25}. Given any subdomain satisfying a suitable geometric condition, they established global approximate controllability of the 2D NS equation by means of four scalar controls acting through time-dependent profiles supported in that subdomain. Very recently, Buffe, Duca, and Parada \cite{BDP26} removed the geometric restriction on the control region and further showed that the spatial profiles can be chosen independently of time. More precisely, they established global approximate controllability in arbitrarily small time for the NS equation on $\mathbb T^d$ with $d=2,3$, by means of finitely many time-independent profiles supported in an arbitrary non-empty open subset.

\subsection{The scheme of the proof}
The proof combines an abstract mixing criterion for Markov chains and a multiplication identity for the symmetrized convection operator used to construct localized forcing modes.
\subsubsection*{A mixing criterion for Markov chains}
The mixing criterion is an extension of Theorem 1.1 in \cite{KNS20} to the case of unbounded noise. To formulate the result, we introduce a separable Hilbert space $H$ endowed with the inner product $\langle\cdot,\cdot\rangle$ and norm $\|\cdot\|$. Let $E$ be a separable Banach space with the norm $\|\cdot\|_E$. Consider a Borel map $S: H\times E\to H$ and a Markov chain $\{X_n\}_{n\ge 0}$ generated by 
\begin{align}\label{MT0}
    X_{n+1}=S(X_n,\eta_{n+1}),
\end{align}
where the noise $\{\eta_n\}_{n\ge 1}$ is a sequence of independent copies of a random variable $\eta^*$ satisfying the following condition.
\begin{enumerate}
    [label=N.,
    ref=N,
    font=\normalfont\bfseries,
    leftmargin=*]
    \item \label{hyp:decomposability}\textbf{Decomposability.} The noise $\eta^*$ has the following expansion
    \begin{align}
    \label{MT1}\eta^*:=\ssum_{j\ge1}\fe_j\xi_j,
    \end{align}
    where $\{\fe_j\}_{j\ge 1}\subset E$ satisfies 
    \begin{align}
    \overline{\Span\{\fe_j| j\ge 1\}}^E=E,
    \end{align}
    the random coefficients $\{\xi_j\}_{j\ge 1}$ are independent with density functions 
    \begin{align}
    \label{MT2}\rho_j\in C^1(\R)\mcap L^\infty(\R),\qquad \forall j\ge 1,
    \end{align}
    and the series in \eqref{MT1} converges almost surely.
\end{enumerate}
\begin{theorem}
    \label{MT} In addition to \eqref{hyp:decomposability}, suppose that the following hypotheses hold for $\{X_n\}_{n\ge 0}$.
    \begin{enumerate}
    [label=H\arabic*.,
    ref=H\arabic*,
    font=\normalfont\bfseries,
    leftmargin=*]
        \item \label{hyp:regularity}\textbf{Regularity.} $S\in C^2(H\times E;H)$ and $S,DS,D^2S$ are bounded on bounded subsets.
        
        \item \label{hyp:compactness}\textbf{Compactness.} $S$ maps each bounded set to a pre-compact subset.
        
        \item \label{hyp:controllability}\textbf{Controllability to a given point.} There is a point $\hat x\in H$ such that for any $\epsilon,R>0$, there is $m=m(\epsilon,R)$ such that for any $x\in B_H(R)$, there are controls $\eta_1,\ldots,\eta_m\in \supp \ell$ satisfying
        \[\|S_m(x;\eta_1,\ldots,\eta_m) -\hat x\|\le \epsilon,\]
        where $S_m$ denotes the $m$-fold iterate of $S$.
        
        \item \label{hyp:linearized}\textbf{Approximate controllability for linearized system.} For any $x\in H$ and $\ell$-almost every $\eta\in E$,
        \begin{align}
            \label{MT3}
             \overline{\ran D_\eta S(x,\eta)}^H=H,
        \end{align}
        where $\ell:=\DDD(\eta^*)$.
        \item \label{hyp:stability}\textbf{Stability and Lyapunov function.} There is a Borel function $\EE:H\times E\to[0,\infty)$ such that 
        \begin{align}
            \label{MT4}d(S(x,\eta),S(x',\eta))\le \exp(\EE(x,\eta))d(x,x'),\qquad \forall x,x'\in H,\ \eta\in E,
        \end{align}
        where $d(x,x'):=1\wedge\|x-x'\|$. Moreover, there is a Borel function $V:H\to[1,\infty)$ and constants $C,c>0$, $\theta\in (0,1)$ such that $V$ is bounded on bounded sets,
        \[V(x)\to\infty,\qquad \|x\|\to\infty,\]
        and
        \begin{align}
            \label{MT5}\E[V(S(x,\eta^*))\exp\left(c\EE(x,\eta^*)\right)]\le C V(x)^\theta,\qquad \forall x\in H.
        \end{align}
    \end{enumerate}
    Then, $\{X_n\}_{n\ge 0}$ has a unique invariant measure $\mu$ satisfying $\langle V,\mu\rangle<\infty$. Moreover, for any $s>0$, there is a positive constant $\kappa_s$ such that 
    \begin{align}
    \label{MT6}\|\DDD(X_n)-\mu\|^*_{\lip(H)}\lesssim_s e^{-\kappa_s n}(1+(\log V(x))^s)
    \end{align}
    for any $n\ge 0$ and initial point $X_0= x\in H$.
\end{theorem}

The main difficulty in extending the controllability approach of \cite{KNS20,KNS20b} to the unbounded noise is to obtain a one-step contraction estimate for sufficiently close initial points. To this end, we use two key ingredients, namely, the non-expansion property of the feedback operators and the joint moment estimate \eqref{MT5} in \eqref{hyp:stability}.

To begin with, consider two initial points $x, x+h\in H$. As in \cite{KNS20}, one needs to find a small change of the noise which compensates for the perturbation $h$ of the initial point. This amounts to finding $z\in\R^m$ such that
\begin{align}
    \label{Intro20}D_\eta S(x,\eta)\iota_m z\approx D_xS(x,\eta)h,\qquad\iota_m z:=\ssum_{j=1}^m z_j\fe_j.
\end{align}
Combining the compactness of $D_xS(x,\eta)$, which is ensured by \eqref{hyp:regularity} and \eqref{hyp:compactness}, with \eqref{hyp:linearized} and the Tikhonov regularization, we obtain a linear feedback operator $z=T_m(x,\eta)h$ such that for any $x\in K\Subset H$, the resulting error in \eqref{Intro20} is small in the operator norm with high probability. Moreover, for any initial point $x\in H$ and profile of the noise $\eta\in E$, the feedback operator $T_m(x,\eta)$ does not expand the norm of $D_xS(x,\eta)$; see \eqref{hyp:feedback_non_expansion} in Proposition \ref{prop_feedback}.

Next, for $x,x'\in H$ with $x\in K\Subset H$ and $h:=x'-x$ sufficiently small, we use this feedback operator $T_m$ to construct a coupling that contracts the distance with high probability. An important consequence of the non-expansion property of $T_m$ is that the distance after one step is bounded by that of the synchronous coupling plus a remainder of order $O(\|h\|^2)$, with a tail probability of order $O(\|h\|)$; see Proposition \ref{prop_local_coupling}. This, together with the joint moment estimate \eqref{MT5} in \eqref{hyp:stability}, ensures a one-step contraction; see \eqref{coupling29}\footnote{In this case, one can simply choose the weight function $W(x)\equiv 1$.}.

Finally, it remains to remove the compactness restriction on $x$. Inspired by \cite{HM08}, we apply feedback coupling in the low-energy regime and synchronous coupling in the high-energy regime. At low energies, the compactness of the solution map $S$  brings the system into a compact set with high probability, where the feedback coupling contracts. At high energies, the Lyapunov structure compensates the expansion under the synchronous coupling, due to the joint moment estimate \eqref{MT5} in \eqref{hyp:stability}. Combining these two mechanisms with a suitable weight function $W\approx V^{1/2}$, we obtain a weighted one-step contraction \eqref{coupling22} for any sufficiently close initial points, which, together with \eqref{hyp:controllability} and \eqref{MT5} in \eqref{hyp:stability}, verifies the conditions required in a variant of Theorem 3.1.7 in \cite{KS12}, and yields exponential mixing. 

\subsubsection*{Approximate controllability of the linearized NS equation.}
The most delicate step in applying Theorem~\ref{MT} to the NS equation with spatially localized degenerate noise is the verification of \eqref{hyp:linearized}.

As in \cite{KNS20}, we reduce the approximate controllability of the linearized NS equation to a saturating-type property of the forcing space, by using the observability of the noise. This observability is established by studying the asymptotics of $\delta^{-\frac12}\int_t^{t+\delta}\beta_*\ddd s$ with $l=0$ and $\delta\to 0$, using a central limit theorem and the Kolmogorov zero-one law; see Proposition \ref{noise_observability} and Lemma \ref{noise_clt}.

The main difficulty in the verification of \eqref{hyp:linearized} lies in the construction of a suitable forcing space. In a general bounded domain, the Stokes eigenfunctions do not admit explicit representations. Moreover, spatial localization precludes the usual saturation property. The key to our construction is a multiplication identity for the symmetrized convection operator $\TT_u v:=\Pi((u\cdot\nabla)v+(v\cdot\nabla)u)$, where $\Pi$ denotes the Leray projection. More precisely, for any $j=1,2$ and $f,g\in C_c^\infty(\OO)$, there exist scalar polynomials $\{\fq_k\}_{k=1}^{12}$ and vector-valued polynomials $\{\fm_k\}_{k=1}^{12}$ of degree at most two such that
\[\nabla^\perp\partial_j(fg)=\ssum_{k=1}^{12}\TT_{\nabla^\perp(f\fq_k)}\nabla^\perp\dive(g\fm_k).\]
Combining this identity with a polynomial approximation argument, we construct $33$ smooth divergence-free vector fields supported in $\OO$ whose linear span satisfies a local saturation condition \eqref{NS3}. Finally, a duality argument, combined with this local saturation condition, the observability of the noise, and a unique continuation theorem by Fabre \cite{Fab96}, yields \eqref{hyp:linearized}.

\subsubsection*{Notation}
We shall use the following standard notation.
\begin{itemize}   
\item For a separable metric space $(\XXX,d_{\XXX})$, $\PPPP(\XXX)$ denotes the space of all probability measures on $\XXX$ endowed with the weak topology. For $f\in C_b(\XXX)$ and $\mu\in \PPPP(\XXX)$, we write
\[\langle f,\mu\rangle=\int_{\XXX} f(y)\mu(\ddd y),\]
where $C_b(\XXX)$ is the space of all bounded continuous functions. The weak topology in $\PPPP(\XXX)$ is metrized by the dual-Lipschitz metric
\begin{align}
    \label{notation1}
    \|\mu_1-\mu_2\|_{\lip(\XXX)}^*:=\sup_{\substack{f\in\lip(\XXX)\\\|f\|_{\lip(\XXX)}\le1}}|\langle f,\mu_1\rangle-\langle f,\mu_2\rangle|.
\end{align}
Here, $\lip(\XXX)$ is the space of all bounded Lipschitz functions endowed with the norm
\[\|f\|_{\lip(\XXX)}:=\|f\|_\infty+\sup_{x,y\in\XXX,\ x\neq y}\frac{|f(x)-f(y)|}{d_{\XXX}(x,y)}.\]
We also need the total variation metric
\begin{align}
    \label{notation2}\|\mu_1-\mu_2\|_{\var}:=\frac{1}{2}\sup_{\substack{f\in L^\infty(\XXX)\\\|f\|_\infty\le 1}}|\langle f,\mu_1\rangle-\langle f,\mu_2\rangle|,
\end{align}
where $L^\infty(\XXX)$ is understood as the space of all bounded measurable functions endowed with the supremum norm. 
\item For a metric space $(\XXX,d_{\XXX})$, $\BB(\XXX)$ denotes the Borel $\sigma$-algebra of $\XXX$, and
\[B_\XXX(x,R):=\{y\in\XXX| d_{\XXX}(x,y)< R\},\qquad B_\XXX(R):=B_\XXX(0,R).\]
\item For Banach spaces $\XXX,\YYY$, $\LL(\XXX;\YYY)$ denotes the space of bounded linear operators. By $K\Subset \XXX$, we mean $K$ is a compact subset of $\XXX$.
\item For a map $L$, $\ran L$ denotes the image of $L$.
\item For a random variable $X$, $\DDD(X)$ is the probability distribution of $X$. For a given distribution $\mu$, we use the notation $X\sim \mu$ to denote $\DDD(X)=\mu$.
\end{itemize}

\section{Proof of Theorem \ref{MT}}\label{sec:criterion}
The goal of this section is to prove Theorem \ref{MT}. Throughout the section, we shall always assume \eqref{hyp:decomposability} and \eqref{hyp:regularity}--\eqref{hyp:stability}. 

For each $x\in H$, let $\PP_x$ be a probability measure such that under $\PP_x$, $\{X_n\}_{n\ge 0}$ is distributed as the Markov chain generated by \eqref{MT0} and issued from $x$. Let $\{\bfX_n\}_{n\ge 0}$ be a process valued in $\bfH:=H\times H$ and $\PP_{\bfx}$ be a probability measure parameterized by $\bfx\in \bfH$. A pair $(\bfX_n,\PP_{\bfx})$ is called a coupling of two copies of $(X_n,\PP_x)$, if under $\PP_{\bfx}$, the distributions of $\{\pi_1\bfX_n\}_{n\ge 0}$ and $\{\pi_2\bfX_n\}_{n\ge 0}$ coincide with that of $\{X_n\}_{n\ge 0}$ under $\PP_{\pi_1\bfx}$ and $\PP_{\pi_2\bfx}$, respectively. Here, for $i=1,2$, $\pi_i$ denotes the projection onto the $i$-th component. The coupling $(\bfX_n,\PP_{\bfx})$  is said to be Markovian if it is a Markov family on $\bfH$. The proof of Theorem~\ref{MT} is based on the classical coupling method. More precisely, we shall construct a coupling satisfying the abstract criterion given in Proposition \ref{prop_coupling_criterion}; see also Theorem~3.1.7 in \cite{KS12}.

\subsection{Construction of regular feedback operators}
The goal of this subsection is as follows. Given $K\Subset H$ and $\epsilon,\delta>0$, we aim to construct a regular map $T:H\times E\to \LL(H;E)$ such that
\[\ell\{\eta|\|D_xS(x,\eta)-D_\eta S(x,\eta)T(x,\eta)\|_{\LL(H)}<\delta\}\ge 1-\epsilon,\qquad \forall x\in K.\]
In view of the Taylor expansion, this yields
\begin{align*}
    \|S(x+h,\eta-T(x,\eta)h)-S(x,\eta)\|\le \delta \|h\|+O(\|h\|^2)
\end{align*}
with high probability. Such a map is obtained via the usual Tikhonov regularization combined with a compactness argument. To formulate the result, we introduce the operator 
\[\iota_m:\R^m\to E,\qquad z\mapsto \ssum_{j=1}^mz_j\fe_j.\]
\begin{prop}\label{prop_feedback}
    For any $K\Subset H$ and $\epsilon,\delta>0$, there is an integer $m\ge 1$ and a map $T_m: H\times E\to \LL(H;\R^m)$ satisfying the following properties.
    \begin{enumerate}[label=F\arabic*.,
    ref=F\arabic*,
    font=\normalfont\bfseries,
    leftmargin=*]
        \item \label{hyp:feedback_regularity}\textbf{Regularity.} $T_m\in C^1(H\times E;\LL(H;\R^m))$ and $T_m$, $DT_m$ are bounded on bounded sets.
        \item \label{hyp:feedback_approximation}\textbf{Approximation with high probability.} It follows that
        \begin{align}
            \label{feedback1}
            \inf_{x\in K}\ell\{\eta|\|D_xS(x,\eta)-D_\eta S(x,\eta)\iota_mT_m(x,\eta)\|_{\LL(H)}<\delta\}\ge 1-\epsilon.
        \end{align}
        \item \label{hyp:feedback_non_expansion}\textbf{Non-expansion.} For any $(x,\eta)\in H\times E$, $\alpha\in[0,1]$, and $h\in H$, it follows 
        \begin{align}
            \label{feedback2}
            \|D_xS(x,\eta)h-\alpha D_\eta S(x,\eta)\iota_mT_m(x,\eta)h\|\le \|D_xS(x,\eta)h\|.
        \end{align}
    \end{enumerate}
\end{prop}
    \begin{proof}
    For simplicity, we write 
    \[J(x,\eta):=D_xS (x,\eta),\qquad A(x,\eta):=D_\eta S(x,\eta).\]
    The proof is divided into the following four steps.

    \noindent\textbf{Step I.} Fix arbitrary $(x,\eta)\in H\times E$. We claim that $J(x,\eta)\in \KK(H)$, where $\KK(H)$ is the space of all compact operators on $H$. To simplify the notation, we shall omit the dependence of $J,A$ on $(x,\eta)$ once they are fixed. This will not cause any confusion. For $t\in(0,1)$ and $h\in H$ satisfying $\|h\|\le 1$, we define 
    \[J_t h=\frac{S(x+th,\eta)-S(x,\eta)}{t}.\]
    By the Taylor expansion, one has 
    \begin{align*}
        J_th - Jh=t\int_0^1(1-s)D_x^2 S(x+sth,\eta)[h,h] \ddd s,
    \end{align*}
    which, together with the regularity hypothesis \eqref{hyp:regularity} of $S$, implies 
    \begin{align}
        \label{feedback3}
        \|J_th - Jh\|\le C_{x,\eta} t.
    \end{align}
    Fix arbitrary $r>0$ and choose $t$ such that $C_{x,\eta}t<\frac{r}{2}$. Note that the hypothesis~\eqref{hyp:compactness} ensures the pre-compactness of the set $J_t(B_H(1))$. Consequently, there are $h_1,\ldots,h_N\in B_H(1)$ such that 
    \[J_t(B_H(1))\subset\mcup_{k=1}^N B_H(J_th_k,r).\]
    For any $h\in B_H(1)$, one can choose $h_k$ such that
    \[\|J_t h-J_th_k\|<r,\]
    and apply \eqref{feedback3} to have
    \[\|J h- J h_k\|\le \|J h-J_th\|+\|J_t h-J_th_k\|+\|J_th_k-Jh_k\|<2r.\]
    This means 
    \[J(B_H(1))\subset\mcup_{k=1}^N B_H(Jh_k,2r),\]
    and thus ensures the compactness of $J$.

    \noindent\textbf{Step I\!I.} In this step, we construct the map $T_m$. Fix arbitrary $(x,\eta)\in H\times E$. For any given $h\in H$, we define $T_m$ via the following Tikhonov regularization problem
    \begin{align}
        \label{feedback4}T_m h:=\argmin_{z\in\R^m}\{\|Jh-A\iota_m z\|^2+m^{-1}|z|^2\}.
    \end{align}
    Since
    \begin{align}
        \label{feedback5}\JJ_m(z):=\|Jh-A\iota_m z\|^2+m^{-1}|z|^2
    \end{align}
    is strictly convex and coercive in the sense that 
    \[\JJ_m(z)\ge m^{-1}|z|^2,\]
    the problem \eqref{feedback4} has a unique solution. Furthermore, we claim that $T_m: H\to \R^m$ is a bounded linear operator and has the explicit expression
    \begin{align}
        \label{feedback6}T_mh =(m^{-1}I+\iota_m^*A^*A\iota_m)^{-1}\iota_m^*A^*Jh.
    \end{align}
    Here, the matrix $m^{-1}I+\iota_m^*A^*A\iota_m$ is invertible, since it is symmetric and positive definite.
    To see this, notice that 
    \[\frac12D \JJ_m(z) \cdot z'=-\langle Jh-A\iota_m z, A\iota_mz'\rangle+m^{-1}z\cdot z',\qquad \forall z,z'\in \R^m,\]
    which implies 
    \[ 0= -\langle Jh-A\iota_m T_mh, A\iota_mz'\rangle+m^{-1}T_m h\cdot z',\qquad \forall z'\in \R^m,\]
    and thus \eqref{feedback6} as claimed. 

    \noindent\textbf{Step I\!I\!I.} The goal of this step is to verify the regularity and non-expansion properties for the map $T_m$. It follows from \eqref{feedback6} and the hypothesis \eqref{hyp:regularity} that $T_m$ is continuous and bounded on bounded sets. We turn to $DT_m$. Write $\MM_m:=m^{-1}I+\iota_m^*A^*A\iota_m$ and fix $(x,\eta)\in H\times E$. It follows that
    \begin{align}\label{feedback7}D\MM_m^{-1} [x',\eta']=-\MM_m^{-1} D\MM_m [x',\eta'] \MM_m^{-1},\qquad \forall  x'\in H,\ \eta'\in E.
    \end{align}
    To estimate the inverse matrix $\MM_m^{-1}$, notice that 
    \[\langle \MM_m z,z\rangle =m^{-1}|z|^2+\|A\iota_m z\|^2,\qquad \forall z\in \R^m,\]
    then one has 
    \begin{align*}
        \|\MM_m^{-1}\|_{\LL(\R^m)}\le m.
    \end{align*}
    Consequently, 
    \begin{align*}
        \|D\MM_m^{-1}\|_{\LL(H\times E;\LL(\R^m))}\le m^2\|\iota_m^*D(A^*A)\iota_m\|_{\LL(H\times E;\LL(\R^m))}
    \end{align*}
    Combining this with \eqref{feedback6}, \eqref{feedback7}, the hypothesis \eqref{hyp:regularity}, and the product rule, we conclude that $DT_m$ is continuous and bounded on bounded sets.

    To establish the non-expansion property, we apply the definition \eqref{feedback4} to derive 
    \begin{align}\label{feedback8}
        \|Jh-A\iota_m T_mh\|^2+m^{-1}|T_mh|^2\le \JJ_m(0)= \|Jh\|^2,
    \end{align}
    which implies 
    \[\|Jh-A\iota_m T_mh\|\le \|Jh\|.\]
    Consequently, for any $\alpha\in [0,1]$, one has 
    \begin{align*}
        \|Jh-\alpha A\iota_m T_mh\|\le (1-\alpha)\|Jh\|+\alpha\|Jh-A\iota_m T_mh\|\le \|Jh\|,
    \end{align*}
    thus verifying the non-expansion property.

    \noindent\textbf{Step I\!V.} In this step, we aim to verify the approximation property, by choosing sufficiently large $m$. Let $\FJ_m(h;x,\eta):=\min_{z\in\R^m}\JJ_m(z;h)$, where $\JJ_m$ is the function defined in \eqref{feedback5}. Define 
    \[L_m(x,\eta):=\sup_{\|h\|\le 1}\FJ_m(h;x,\eta).\]
    By the definition of $T_m$, it follows that
    \begin{align*}
       \FJ_m(h)=\|Jh-A\iota_m T_mh\|^2+m^{-1}|T_mh|^2,
    \end{align*}
    which implies 
    \begin{align}
        \label{feedback9}\|J(x,\eta) -A(x,\eta)\iota_mT_m(x,\eta)\|_{\LL(H)}^2&\notag\le \left\|\left(\begin{matrix}
        J(x,\eta) -A(x,\eta)\iota_mT_m(x,\eta)\\m^{-\frac12}T_m(x,\eta)
    \end{matrix}\right)\right\|^2\\&=L_m(x,\eta).
    \end{align}
    Therefore, it suffices to show that for any $K\Subset H$ and $\epsilon,\delta>0$, there is a positive integer $m$ such that
    \begin{align}
        \label{feedback10}
         \inf_{x\in K}\ell\{\eta|L_m(x,\eta)<\delta^2\}\ge 1-\epsilon.
    \end{align}
    The verification of the above estimate is carried out in the following three substeps. 

    \noindent\textit{Substep I.} First, we fix arbitrary $x\in H$ and show that 
    \begin{align}
        \label{feedback11}\lim_{m\to\infty}L_m(x,\eta)=0
    \end{align}
    for $\ell$-almost every $\eta\in E$. Indeed, by the hypothesis \eqref{hyp:linearized}, \eqref{MT3} holds for almost all $\eta\in E$. Fix such $\eta$. Since $\overline{\Span\{\fe_j| j\ge 1\}}^E=E,$ one has 
    \begin{align}
        \label{feedback12}\overline{\mcup_{m\ge 1}\ran\iota_m}^E=E,
    \end{align}
    which, together with \eqref{MT3} and $A(x,\eta)\in \LL(E;H)$, gives
    \[\overline{\mcup_{m\ge 1}\ran A\iota_m}^H=H.\]
    Let $\varepsilon>0$ be arbitrary. Applying the compactness of $J$ combined with the fact 
    \[H=\mcup_{m\ge 1}\mcup _{z\in \R^m} B_H(A\iota_m z,\varepsilon),\]
    which is ensured by \eqref{MT3} and \eqref{feedback12}, implies the existence of $m_1,\ldots,m_N$ and $z_1,\ldots,z_N$ satisfying $z_i\in\R^{m_i}$ and 
    \[J(\overline{B_H(1)})\subset \mcup_{i=1}^N B_H(A\iota_{m_i} z_i,\varepsilon).\]
    Therefore, for any $h\in H$ satisfying $\|h\|\le 1$, there exists $i=1,\ldots,N$ such that 
    \[\|J h-A\iota_{m_i}z_i\|<\varepsilon.\]
    For sufficiently large $m$, this implies 
    \begin{align*}
        \FJ_m(h;x,\eta)\le \|J h-A\iota_{m_i}z_i\|^2+m^{-1}|z_i|^2<\varepsilon^2+\frac{\max_{1\le i\le N}|z_i|^2}{m},
    \end{align*}
    which, together with taking supremum in $h$ and then sending $m\to\infty$, yields \eqref{feedback11}.

    \noindent\textit{Substep I\!I.} Next, we show that 
    \begin{align}
        \label{feedback13}
        L_{m+1}(x,\eta)\le L_{m}(x,\eta),\qquad \forall x\in H,\ \eta\in E,\ m\ge 1.
    \end{align}
    To see this, for any $z\in\R^m$, by extending by zero so that $z\in \R^{m+1}$, one has 
    \[A\iota_{m+1}z=A\iota_mz.\]
    Then, for any $h\in H$ and $z\in\R^m$, it follows that
    \begin{align*}
        \FJ_{m+1}(h)\le \|Jh-A\iota_{m+1}z\|^2+m^{-1}|z|^2= \|Jh-A\iota_{m}z\|^2+m^{-1}|z|^2,
    \end{align*}\
    which implies 
    \[\FJ_{m+1}(h)\le \FJ_m(h)\]
    and thus \eqref{feedback13}.

    \noindent\textit{Substep I\!I\!I.} Finally, we are in a position to prove \eqref{feedback10}. Fix arbitrary $K\Subset H$ and $\epsilon,\delta>0$. Notice that by \eqref{feedback9}, $L_m(x,\eta)$ is continuous in $(x,\eta)$, which implies that for any fixed $\eta\in E$, the function $x\mapsto \I_{\{x|L_m(x,\eta)<\delta^2\}}$ is lower semi-continuous. Together with the Fatou lemma, this yields the lower semi-continuity of 
    \[p_m(x):=\ell\{\eta|L_m(x,\eta)<\delta^2\}.\]
    Consequently, for each $m\ge 1$, $U_m:=\{x| p_m(x)>1-\epsilon\}$ is an open set. Moreover, from \eqref{feedback11} and \eqref{feedback13}, for each $x\in H$, $p_m(x)$ is non-decreasing in $m$ and 
    \[\lim_{m\to\infty}p_m(x)=1.\]
    This gives 
    \[U_{m}\subset U_{m+1}, \qquad \mcup_{m\ge 1} U_m=H.\]
    Now since $K$ is pre-compact, there exists $m_*\ge 1$ such that 
    \[K\subset \mcup_{m=1}^{m_*}U_{m}=U_{m_*},\]
    which means that for any $x\in K$, 
    \[\ell\{\eta|L_{m_*}(x,\eta)<\delta^2\}>1-\epsilon.\]
    This verifies \eqref{feedback10} and thus \eqref{feedback1}.
    \end{proof}

    \subsection{Construction of the coupling}
    In this subsection, we construct a coupling satisfying the conclusions of Proposition~\ref{prop_coupling}. We start with a one-step coupling for sufficiently close initial states.
    \begin{prop}\label{prop_local_coupling}
        For any $K\Subset H$ and $\epsilon,\delta>0$, there are constants $r\in(0,1)$, $C>0$, a probability space $(\Omega,\FF,\PP)$, and measurable functions
        \[\eta,\tilde\eta: K\times \overline{B_H(r)}\times\Omega\to E\]
        such that for any $x\in K$ and $h\in \overline{B_H(r)}$, the following statements hold.
        \begin{enumerate}
            \item $\DDD(\eta(x,h;\cdot))=\DDD(\tilde\eta(x,h;\cdot))=\ell$.
            \item Define $X:=S(x,\eta(x,h;\cdot))$, $Y:=S(x+h,\tilde\eta(x,h;\cdot))$, and $\tilde Y:=S(x+h,\eta(x,h;\cdot))$. Then, it follows 
            \begin{align}
                \label{coupling1}
                \PP\{\|X-Y\|\le \delta\|h\|\}\ge 1-\epsilon,
            \end{align}
            and 
            \begin{align}
                \label{coupling2}
                \PP\{\|Y-X\|>\|\tilde Y-X\|+C\|h\|^2\}\le C\|h\|.
            \end{align}
        \end{enumerate}
    \end{prop}
    \begin{proof}
        \textbf{Step I.} In this step, we construct a transformation of probability measures on $\R^m$. Fix $K\Subset H$, $\epsilon,\delta>0$. Applying Proposition \ref{prop_feedback} with the parameters $\epsilon,\delta$ replaced by $\frac{\epsilon}{3},\frac{\delta}{2}$ respectively, one obtains an integer $m$ and a map $T_m: H\times E\to \LL(H;\R^m)$ satisfying the three properties therein. Let 
        \[Z_m:=(\xi_1,\ldots,\xi_m),\qquad \WW_m:=\ssum_{j>m} \fe_j\xi_j,\]
        where $\fe_j,\xi_j$ are given in the expansion \eqref{MT1}. Denote by $\mu_m,\lambda_m$ the laws of $Z_m,\WW_m$, respectively. Then, one has 
        \begin{align}
            \label{coupling2-1}\eta^*= \iota_m Z_m+\WW_m,\qquad \DDD(Z_m,\WW_m)=\mu_m\otimes \lambda_m,\qquad \mu_m(\ddd z)=\Pi_{j=1}^m\rho_j(z_j)\ddd z,
        \end{align}
        where $\rho_j$ is the density function of $\xi_j$. Choose $M>0$ sufficiently large so that
        \begin{align}
            \label{coupling2-2}\mu_m\otimes \lambda_m\{(z,w)||z|\le M,\ \|w\|_E\le M\}> 1-\frac{\epsilon}{3}.
        \end{align}
        Let $\chi_M\in C_c^\infty(\R^m)$ be a cut-off function satisfying $0\le \chi_M\le 1$ and 
        \[\chi_M(z)=\begin{cases}
            1\qquad |z|\le M,\\
            0,\qquad |z|\ge 2M.
        \end{cases}\]
        For $z\in \R^m$, $w\in E$, $x\in K$, and sufficiently small $h\in H$, we define 
        \[F_{w,x,h}(z):=z-\I_{\{\|w\|_E\le M\}}\chi_M(z)T_m(x,\iota_mz+w)h,\]
        and 
        \begin{align}\label{coupling3}
            \nu_{w,x,h}:=(F^{-1}_{w,x,h})_*\mu_m.
        \end{align}
        Here, the invertibility of $F$ for each given $w,x$, and small $h$ is proved in the next step.

        \noindent\textbf{Step I\!I.} To see the invertibility of $F$, we first establish an estimate for $D_zF_{w,x,h}(z)$. For any $z'\in\R^m$, it follows that 
        \begin{align}\label{coupling4}
            (I-D_z F_{w,x,h}(z))\cdot z'&= \I_{\{\|w\|_E\le M\}} (D_z\chi_M(z)\cdot z') T_m(x,\iota_mz+w)h\notag\\&\qquad+\I_{\{\|w\|_E\le M\}}\chi_M(z) (D_\eta T_m(x,\iota_mz+w)[\iota_mz'])h.
        \end{align}
        If $\|w\|_E>M$ or $|z|\ge 2M$, then the right-hand side vanishes. Otherwise, one has
        \[\|\iota_m z+w\|_E\le M+2M\|\iota_m\|_{\LL(\R^m;E)}.\]
        Together with the boundedness of $K$, this gives the boundedness of $T_m,D_\eta T_m$, which yields
        \begin{align*}
            \|I-D_z F_{w,x,h}(z)\|_{\LL(\R^m)}\le C_0\|h\|,
        \end{align*}
        where $C_0>0$ does not depend on $w,x,h$. By proceeding similarly as above and enlarging $C_0$ if necessary, one obtains
        \begin{align}
            \label{coupling5}
            |z-F_{w,x,h}(z)|+\|I-D_z F_{w,x,h}(z)\|_{\LL(\R^m)}\le C_0\|h\|.
        \end{align}

        Now choose $r\in (0,1)$ such that $C_0r<\frac{1}{2}$ and fix $w\in E$, $x\in K$, $h\in \overline{B_H(r)}$. From the estimate \eqref{coupling5}, for any $z\in \R^m$, it follows that $D_zF_{w,x,h}(z)$ is invertible and thus $F_{w,x,h}(\cdot)$ is a local $C^1$-diffeomorphism around $z$. Moreover, for any $z'\in \R^m$, an application of \eqref{coupling5} implies that the map 
        \[z\mapsto z'-(F_{w,x,h}(z)-z)\]
        is a contraction. Consequently, there is a unique fixed point for the above map, which is the unique solution of 
        \[F_{w,x,h}(z)=z'.\]
        Since $F_{w,x,h}(\cdot)$ is bijective and a local $C^1$-diffeomorphism everywhere, we conclude that it is a global $C^1$-diffeomorphism. In particular, this ensures that the probability measure $\nu_{w,x,h}$ given in \eqref{coupling3} is well-defined. 

        \noindent\textbf{Step I\!I\!I.} In this step, we estimate the total variation distance between $\nu_{w,x,h}$ and $\mu_m$. Fix arbitrary $w\in E$, $x\in K$, and $h\in \overline{B_H(r)}$. We claim that there exists a positive constant $C_1$ independent of $w,x,h$ such that 
        \begin{align}
            \label{coupling6}\|\nu_{w,x,h}-\mu_m\|_{\var}\le C_1 \|h\|,
        \end{align}
        where $\|\cdot\|_{\var}$ denotes the total variation distance defined in \eqref{notation2}. Indeed, write 
        \[p_m(z):=\Pi_{j=1}^m \rho_j(z_j),\]
        and notice that by the definition \eqref{coupling3} and change of variables, for any Borel set $A\subset \R^m$, one has 
        \begin{align*}
            \nu_{w,x,h}(A)&=\mu_m(F_{w,x,h}(A))= \int_{\R^m}\I_{F_{w,x,h}(A)}(z)p_m(z)\ddd z\\&=\int_{\R^m}\I_{A}(z')p_m\big(F_{w,x,h}(z')\big) |\det D_zF_{w,x,h}(z')|\ddd z'.
        \end{align*}
        Consequently, it follows that 
        \begin{align}\label{coupling6-1}
            \nu_{w,x,h}(\ddd z)=p_m\big(F_{w,x,h}(z)\big) |\det D_zF_{w,x,h}(z)|\ddd z,
        \end{align}
        which, together with \eqref{coupling2-1}, the definition of $F_{w,x,h}$, and Proposition 1.2.7 in \cite{KS12}, implies 
        \begin{align}
            \label{coupling7}
            \|\nu_{w,x,h}-\mu_m\|_{\var}&=\frac{1}{2}\int_{\R^m}\big|p_m(z)-p_m\big(F_{w,x,h}(z)\big) |\det D_zF_{w,x,h}(z)|\big|\ddd z\notag\\&=\frac{1}{2}\int_{B_{\R^m}(2M)}\big|p_m(z)-p_m\big(F_{w,x,h}(z)\big) |\det D_zF_{w,x,h}(z)|\big|\ddd z\notag\\&\le \frac{1}{2}\int_{B_{\R^m}(2M)}\big|p_m(z)-p_m\big(F_{w,x,h}(z)\big) \big|\ddd z\notag\\&\quad +\frac{1}{2}\int_{B_{\R^m}(2M)}p_m\big(F_{w,x,h}(z)\big)\big|1- |\det D_zF_{w,x,h}(z)|\big|\ddd z\notag\\&=:I_1+I_2.
        \end{align}
        The estimate for $I_1$ is obtained in the following way. Notice that for $z\in B_{\R^m}(2M)$, by using \eqref{coupling5}, one has 
        \[|F_{w,x,h}(z)|\le |z|+|F_{w,x,h}(z)-z|<2M+1.\]
        On the other hand, the condition \eqref{MT2} for the density function $\rho_j$ ensures 
        \[C_1':=\|\nabla p_m\|_{L^\infty(B_{\R^m}(2M+1))}<\infty.\]
        Consequently, it follows that
        \begin{align}
            \label{coupling8}
            I_1\le \frac{C_1'}{2}\int_{B_{\R^m}(2M)}|F_{w,x,h}(z)-z|\ddd z\le \frac{C_1'C_0|B_{\R^m}(2M)|}{2}\|h\|.
        \end{align}
        We turn to the estimate for $I_2$. Since the determinant is a polynomial in the matrix entries, it is Lipschitz continuous on bounded subsets of $\mathbb R^{m\times m}$. Consequently, by \eqref{coupling5}, one has
        \begin{align*}
        \bigl|1-|\det D_zF_{w,x,h}(z)|\bigr|&\le |1-\det D_zF_{w,x,h}(z)|\le C_m\|I-D_zF_{w,x,h}(z)\|\\&\le C_m C_0\|h\|,
        \end{align*}
        which implies
        \begin{align}
            \label{coupling9}
            I_2\le \frac{C_0C_m}{2}\|p_m\|_\infty|B_{\R^m}(2M)|\|h\|.
        \end{align}
        Here, $\|p_m\|_\infty<\infty$ is ensured by \eqref{MT2}. Combining \eqref{coupling7}--\eqref{coupling9} yields \eqref{coupling6}.

        \noindent\textbf{Step I\!V.} This step is devoted to the construction of the couplings $\eta,\tilde\eta$. Notice that by applying the formula \eqref{coupling6-1} combined with the fact that
        \[(z;w,x,h)\mapsto F_{w,x,h}(z),\qquad (z;w,x,h)\mapsto D_z F_{w,x,h}(z)\]
        are jointly Borel measurable, we conclude that the map
        \[(w,x,h)\mapsto \nu_{w,x,h},\qquad E\times K\times \overline{B_H(r)}\to \PPPP(\R^m)\]
        is Borel measurable. This, together with Theorem 1.2.28 in \cite{KS12}, gives the existence of a maximal coupling $(z(w,x,h;\cdot),z'(w,x,h;\cdot))$ for $(\mu_m,\nu_{w,x,h})$ defined on a probability space $(\hat\Omega,\hat\FF,\hat\PP)$. In particular, one has 
        \begin{align}
            \label{coupling10}
            \hat \PP\{z(w,x,h;\cdot)\neq z'(w,x,h;\cdot)\}=\|\mu_m-\nu_{w,x,h}\|_{\var}\le C_1\|h\|.
        \end{align}
        Now consider the product probability space 
        \[(\Omega,\FF,\PP):=( E\times \hat\Omega, \BB(E)\otimes \hat\FF,\lambda_m\otimes \hat\PP),\qquad \lambda_m=\DDD\big(\ssum_{j> m}\fe_j\xi_j\big),\]
        and define
        \begin{align*}
            \eta(x,h;w,\hat\omega)&:=w+\iota_m z(w,x,h;\hat\omega),\\
            \tilde\eta(x,h;w,\hat\omega)&:=w+\iota_m F_{w,x,h}\big(z'(w,x,h;\hat\omega)\big).
        \end{align*}
        Note that for any $A\in \BB(E)$ and $B\in \BB(\R^m)$, by the Fubini theorem, it follows
        \[\PP\{w\in A, z\in B\}=\int_A \hat\PP\{z\in B\}\lambda_m(\ddd w)=\mu_m(B)\lambda_m(A),\]
        which implies $\DDD(\eta(x,h;\cdot))=\ell$. Similarly, $\DDD(\tilde\eta(x,h;\cdot))=\ell$ and the first statement holds.

        \noindent\textbf{Step V.} Finally, we prove \eqref{coupling1} and \eqref{coupling2}. Let
        \[X:=S(x,\eta(x,h;\cdot)),\qquad Y:=S(x+h,\tilde\eta(x,h;\cdot)),\qquad \tilde Y:=S(x+h,\eta(x,h;\cdot)).\]
        Define
        \[\NN:= \{(w,\hat\omega)| z(w,x,h;\hat\omega)\neq z'(w,x,h;\hat\omega)\}.\]
        An application of the Fubini theorem combined with \eqref{coupling10} gives
        \begin{align}
            \label{coupling11}\PP(\NN)\le C_1\|h\|,
        \end{align}
        while on the event $\NN^c$, it follows that 
        \begin{align*}\tilde\eta=w+\iota_m F_{w,x,h}(z)=\eta-\tilde\chi_M(w,z)\iota_mT_m(x,\eta)h,
        \end{align*}
        where $\tilde\chi_M(w,z):=\I_{\{\|w\|_E\le M\}}\chi_M(z)$. Together with the Taylor expansion 
        \begin{align*}
            S(x+h,\tilde\eta)-S(x,\eta)&=D_xS (x,\eta)h+D_\eta S(x,\eta)(\tilde\eta-\eta)+\RR_1,
        \end{align*}
        where 
        \[\RR_1:=\int_0^1(1-t)D^2S(x+th,\eta+t(\tilde\eta-\eta))[(h,\tilde\eta-\eta),(h,\tilde\eta-\eta)]\ddd t,\]
        this yields
        \begin{align}\label{coupling12}
            Y-X= D_xS (x,\eta)h-\tilde\chi_M(w,z)D_\eta S(x,\eta)\iota_mT_m(x,\eta)h+\RR_1
        \end{align}
        on the event $\NN^c$. Moreover, on $\NN^c\cap \{\tilde\chi_M>0\}$, one has 
        \begin{align}
            \label{coupling13}\|\eta\|_E\le  \|w\|_E+\|\iota_m\|_{\LL(\R^m;E)}|z|\le M+2M\|\iota_m\|_{\LL(\R^m;E)},
        \end{align}
        which, together with the fact $x\in K$, $h\in\overline{B_H(r)}$, and property \eqref{hyp:feedback_regularity} in Proposition \ref{prop_feedback}, yields
        \begin{align}
            \label{coupling14}\|\tilde\eta-\eta\|_E\le C_2\|h\|
        \end{align}
        for some $C_2>0$. Combining \eqref{coupling12}--\eqref{coupling14} with property \eqref{hyp:feedback_non_expansion} in Proposition \ref{prop_feedback} and the hypothesis \eqref{hyp:regularity}, one gets
        \begin{align}
            \label{coupling15}
            \|Y-X\|\le \|D_xS (x,\eta)h\|+C_3\|h\|^2
        \end{align}
        on $\NN^c\cap \{\tilde\chi_M>0\}$, where the constant $C_3>0$ does not depend on $x,h,w,\hat \omega$. On the other hand, an application of the Taylor expansion again gives
        \begin{align}
            \label{coupling16}\tilde Y-X=  D_xS (x,\eta)h+\int_0^1(1-t)D^2S(x+th,\eta)[(h,0),(h,0)]\ddd t,
        \end{align}
        where 
        \begin{align}\label{coupling17}
            \left\|\int_0^1(1-t)D^2S(x+th,\eta)[(h,0),(h,0)]\ddd t\right\|\le C_4\|h\|^2
        \end{align}
        on the event $\{\tilde\chi_M>0\}$. Here, the constant $C_4>0$ is independent of $x,h,w,\hat \omega$. Now plugging \eqref{coupling16} and \eqref{coupling17} into \eqref{coupling15} leads to
        \begin{align}
            \label{coupling18}
            \|Y-X\|\le \|\tilde Y-X\|+(C_3+C_4)\|h\|^2
        \end{align}
        on $\NN^c\cap \{\tilde\chi_M>0\}$. Notice that on $\NN^c\cap\{\tilde\chi_M=0\}$, one has $\tilde Y=Y$ and thus \eqref{coupling18} holds on $\NN^c$. This, together with \eqref{coupling11}, verifies \eqref{coupling2}.

        We turn to the proof of \eqref{coupling1}. Define 
        \begin{align}
            \label{coupling19}\GG_x:=\{\eta|\|D_xS(x,\eta)-D_\eta S(x,\eta)\iota_mT_m(x,\eta)\|_{\LL(H)}<\delta/2\}\subset E
        \end{align}
        and 
        \[G:=\{\eta\in \GG_x,\ |z|\le M,\ \|w\|_E\le M\}.\]
        By property \eqref{hyp:feedback_approximation} in Proposition \ref{prop_feedback} and \eqref{coupling2-2}, it follows that
        \begin{align}\label{coupling20}
            \PP(G^c)\le \frac{2\epsilon}{3}.
        \end{align}
        Since on $\NN^c\cap G$, one has $\tilde\chi_M(w,z)=1$, then from \eqref{coupling12}, the definition \eqref{coupling19}, and the fact $h\in\overline{B_H(r)}$, it follows that 
        \begin{align*}
            \|Y-X\|&\le \|D_xS (x,\eta)h-D_\eta S(x,\eta)\iota_mT_m(x,\eta)h\|+C_3\|h\|^2\\&\le \frac{\delta}{2}\|h\|+C_3r\|h\|.
        \end{align*}
        Shrinking $r$ if necessary so that $C_3 r\le \frac{\delta}{2}$ leads to
        \[\|Y-X\|\le \delta\|h\|\]
        on the event $\NN^c\cap G$. Consequently, by combining this with \eqref{coupling11} and \eqref{coupling20}, one gets
        \begin{align*}
            \PP\{\|Y-X\|\le \delta\|h\|\}\ge \PP(\NN^c\cap G)\ge 1-C_1r-\frac{2\epsilon}{3}.
        \end{align*}
        This, together with shrinking $r$ again in order to have $C_1r\le \frac{\epsilon}{3}$, verifies \eqref{coupling1}.
    \end{proof}
    For a coupling $(\bfX_n,\PP_{\bfx})$ of two copies of $(X_n,\PP_x)$, with slight abuse of notation, we write $\bfx=(x,x')$ and denote by $X_n,X_n'$ the first and second components of $\bfX_n$, respectively.
    \begin{prop}\label{prop_coupling}
        There exists a Markovian coupling $(\bfX_n,\PP_{\bfx})$, constants $p,r\in (0,1)$, $\CC\ge 1$, and a Borel function $W:H\to [1,\infty)$ satisfying
        \begin{align}\label{coupling21}
            V(x)^{\frac{1}{2}}\le W(x)\le \CC V(x)^{\frac{1}{2}},\qquad \forall x\in H
        \end{align}
        such that the following statements hold.
        \begin{enumerate}[label=C\arabic*.,
        ref=F\arabic*,
        font=\normalfont\bfseries,
        leftmargin=*]
        \item \label{hyp:local_contraction} \textbf{Weighted local contraction.} For any $x,x'\in H$ satisfying $d(x,x'):=1\wedge\|x-x'\| \le r$, it follows that
        \begin{align}
            \label{coupling22}
            \E_{\bfx} \big(W(X_1)d(X_1,X_1')^p\big)\le \frac{1}{2}W(x) d(x,x')^p.
        \end{align}
        \item \label{hyp:lower_bound} \textbf{Lower bound.} For any $x,x'\in H$ and $\Gamma\in \BB(\bfH)$, it follows that
        \begin{align}
            \label{coupling23}
            \PP_{\bfx}\{\bfX_1\in\Gamma\}\ge d(x,x') \PP_x\otimes\PP_{x'}\{\bfX_1\in\Gamma\}.
        \end{align}
    \end{enumerate}
    \end{prop}
    \begin{proof}
        \textbf{Step I.} In this step, we construct the weight function $W$. Let $\eta^*$ be a random variable distributed as $\ell$ defined on a probability space $(\Omega_*,\FF_*,\PP_*)$. By the hypothesis \eqref{hyp:stability}, for any $A\in\FF_*$, $x\in H$, and $p\in(0,c/2)$, where $c$ is the constant in \eqref{MT5}, it follows that 
        \begin{align}
            \label{coupling24}\E_*\left(V(S(x,\eta^*))^{\frac{1}{2}}\exp\left(p\EE(x,\eta^*)\right)\I_A\right)&\le \big[\E_*\left(V(S(x,\eta^*))\exp\left(c\EE(x,\eta^*)\right)\right)\big]^{\frac{1}{2}}\PP_*(A)^{\frac{1}{2}}\notag\\&\le \CC_0V(x)^{\frac{\theta}{2}}\PP_*(A)^{\frac{1}{2}}.
        \end{align}
        Here, $\theta,V,\EE$ are given in \eqref{hyp:stability} and $\CC_0>0$ is a constant. Let $\CC_*\ge 1$, $R>0$, and $B_E\subset E$ be a closed ball, which are to be chosen in the third step. Enlarging $R>0$ if necessary, we assume that $\{x| V(x)\le R\}\neq\emptyset$. By the hypothesis \eqref{hyp:compactness}, 
        \begin{align}
            \label{coupling25}K:=\overline{S(\{x|V(x)\le R\}\times B_E)}^H
        \end{align}
        is a compact set. Define the weight function
        \begin{align}
            \label{coupling26}W(x):=V(x)^{\frac{1}{2}} (\I_K(x)+ \CC_*\I_{K^c}(x)).
        \end{align}
        It is clear that $W$ is a Borel function and satisfies \eqref{coupling21}.

        \noindent\textbf{Step I\!I.} In this step, we aim to construct a transition kernel $\mu_{\bfx}(\cdot)$. We distinguish between two cases. 

        \noindent\textit{Case I.} Suppose that $\bfx=(x,x')$ satisfies
        \begin{align}\label{coupling27}
            x\in K \mcap \{V\le R\},\qquad \|h\|\le r,\qquad h:=x'-x
        \end{align}
        for some positive constant $r$. Let $r_1,\CC_1$ be the constants corresponding to $K$ and $\epsilon,\delta>0$, as indicated in Proposition \ref{prop_local_coupling}. Denote by
        \[\eta=\eta(x,h;\cdot),\qquad\tilde\eta=\tilde\eta(x,h;\cdot)\]
        the random variables given therein. Define
        \[X:=S(x,\eta),\qquad Y:=S(x',\tilde\eta),\qquad \tilde Y:=S(x',\eta).\]
        Let $\mu_{\bfx}$ denote the law of $(X,Y)$. We claim that if 
        \begin{align}
            \label{coupling28}
            r\le \min\{r_1,\CC^{-1}_1\},
        \end{align}
        then one has
        \begin{align}\label{coupling29}
            \int_{\bfH}W(y)d(y,y')^p\mu_{\bfx}(\ddd y,\ddd y')\le \CC_*\CC_0\left(\delta^p+2^p\sqrt{\epsilon}+\sqrt{\CC_1}r^{\frac12-p}\right)W(x)d(x,x')^p.
        \end{align}
        Indeed, we write
        \[\NN_1:=\{d(X,Y)\le \delta d(x,x')\},\qquad \NN_2:=\{d(X,Y)>d(X,\tilde Y)+\CC_1d(x,x')^2\}.\]
        Since $s\mapsto 1\wedge s$ is a non-decreasing 1-Lipschitz function and $\|x-x'\|\le r<1$, from Proposition \ref{prop_local_coupling}, it follows that
        \begin{align}
            \label{coupling30}\PP(\NN_1)\ge 1-\epsilon,\qquad \PP(\NN_2)\le \CC_1d(x,x').
        \end{align}
        Notice that by the definitions of $\NN_2$, the hypothesis \eqref{hyp:stability}, and \eqref{coupling28}, on the random event $\NN_2^c$, one has 
        \begin{align*}
            d(X,Y)\le \exp(\EE(x,\eta))d(x,x')+\CC_1d(x,x')^2\le 2\exp(\EE(x,\eta))d(x,x').
        \end{align*}
        Together with the definition of $\NN_1$, this yields the following pathwise estimate
        \begin{align*}
            d(X,Y)\le
        \begin{cases}
        \delta d(x,x'),              & \text{on } \NN_1,\\
        2\exp(\EE(x,\eta))d(x,x'), & \text{on } \NN_1^c\mcap\NN_2^c,\\
        1,                          & \text{on } \NN_1^c\mcap\NN_2.
        \end{cases}
        \end{align*}
        An application of the above estimate combined with \eqref{coupling24}, \eqref{coupling26}, and \eqref{coupling30} yields
        \begin{align*}
            \int_{\bfH}\!W(y)d(y,y')^p\mu_{\bfx}(\ddd y,\ddd y')&=\E(W(X)d(X,Y)^p)\notag\\&\le \CC_* \delta^p d(x,x')^p\E \big(V(X)^{\frac{1}{2}}\big)+ \CC_*\E \big(V(X)^{\frac{1}{2}}\I_{\NN_1^c\cap \NN_2}\big)\notag\\&\quad+ \CC_*2^pd(x,x')^p \E\big(V(X)^{\frac{1}{2}}\exp(p\EE(x,\eta))\I_{\NN_1^c\cap\NN_2^c}\big)\notag\\&\le \CC_*\CC_0 V(x)^{\frac{\theta}{2}}\big(\delta^p d(x,x')^p+\PP(\NN_2)^{\frac12}+2^pd(x,x')^p\PP(\NN_1^c)^{\frac12}\big)\notag\\&\le \CC_*\CC_0 V(x)^{\frac{\theta}{2}}d(x,x')^p\big(\delta^p +\sqrt{\CC_1}d(x,x')^{\frac{1}{2}-p}+2^p\sqrt{\epsilon}\big).
        \end{align*}
        Together with shrinking $p$ if necessary so that $p<\frac{1}{2}$ and applying $\theta\in (0,1)$, $d(x,x')\le r$, this yields \eqref{coupling29}.

        \noindent\textit{Case I\!I.} Suppose that the condition \eqref{coupling27} is not satisfied for $\bfx$. We define $\mu_{\bfx}$ as the law of $(S(x,\eta^*),S(x',\eta^*))$, where $\eta^*$ is a random variable distributed as $\ell$. Let $x\notin K\cap \{V\le R\}$ satisfy $\|x-x'\|\le r$. We claim that if $V(x)\le R$, then one has 
        \begin{align}\label{coupling31}
             \int_{\bfH}\!W(y)d(y,y')^p\mu_{\bfx}(\ddd y,\ddd y')\le \left(\frac{\CC_0}{\CC_*}+\CC_0\ell(B_E^c)^{\frac{1}{2}}\right)W(x)d(x,x')^p,
        \end{align}
        and if $V(x)> R$, then it follows
        \begin{align}
            \label{coupling32}\int_{\bfH}\!W(y)d(y,y')^p\mu_{\bfx}(\ddd y,\ddd y')\le \CC_0\CC_* R^{-\frac{1-\theta}{2}}W(x)d(x,x')^p.
        \end{align}
        Indeed, by applying \eqref{MT4}, one obtains
        \begin{align}
            \label{coupling33}
            \int_{\bfH}\!W(y)d(y,y')^p\mu_{\bfx}(\ddd y,\ddd y')&=\int_E W(S(x,\eta))d(S(x,\eta),S(x',\eta))^p\ell(\ddd \eta)\notag\\&\le d(x,x')^p\int_E W(S(x,\eta))\exp (p\EE(x,\eta))\ell(\ddd\eta).
        \end{align}
        Notice that if $V(x)\le R$, then by the definition \eqref{coupling25} of $K$, one has
        \[W(S(x,\eta))= V(S(x,\eta))^{\frac{1}{2}},\qquad \forall \eta\in B_E,\]
        which, combined with \eqref{coupling24}, implies 
        \begin{align}\label{coupling34}
            \int_E W(S(x,\eta))\exp (p\EE(x,\eta))\ell(\ddd\eta)&\le \int_{B_E} V(S(x,\eta))^{\frac{1}{2}}\exp (p\EE(x,\eta))\ell(\ddd\eta)\notag\\&\quad+\CC_*\int_{B_E^c} V(S(x,\eta))^{\frac{1}{2}}\exp (p\EE(x,\eta))\ell(\ddd\eta)\notag\\&\le  \CC_0 V(x)^{\frac{1}{2}}\big(1+\CC_*\ell(B_E^c)^{\frac{1}{2}}\big). 
        \end{align}
        Since $x\notin K\cap \{V\le R\}$ and $V(x)\le R$, we conclude that $x\notin K$ and thus
        \[W(x)=\CC_*V(x)^{\frac{1}{2}}.\]
        This, together with \eqref{coupling33} and \eqref{coupling34}, implies \eqref{coupling31}. We turn to \eqref{coupling32}. If $V(x)>R$, then by applying \eqref{coupling24}, it follows that
        \begin{align}\label{coupling35}
            \int_E W(S(x,\eta))\exp (p\EE(x,\eta))\ell(\ddd\eta)&\le \CC_*\int_{E} V(S(x,\eta))^{\frac{1}{2}}\exp (p\EE(x,\eta))\ell(\ddd\eta)\notag\\&\le  \CC_0\CC_* R^{-\frac{1-\theta}{2}}V(x)^{\frac{1}{2}}\le  \CC_0\CC_* R^{-\frac{1-\theta}{2}}W(x),
        \end{align}
        which, combined with \eqref{coupling33}, verifies \eqref{coupling32}.

        \noindent\textbf{Step I\!I\!I.} We determine the parameters introduced above. Let $p\in (0,\frac{1\wedge c}{2})$. Choose sufficiently large $\CC_*,R,R'>0$ and take $B_E:=\overline{B_E(0,R')}$ so that 
        \[\frac{\CC_0}{\CC_*}+\CC_0\ell( B_E^c)^{\frac{1}{2}}\le \frac{1}{4},\qquad  \CC_0\CC_* R^{-\frac{1-\theta}{2}}\le \frac{1}{4}.\]
        Take $\delta,\epsilon>0$ sufficiently small such that 
        \[\CC_*\CC_0\left(\delta^p+2^p\sqrt{\epsilon}\right)\le \frac{1}{8}.\]
        In addition to \eqref{coupling28}, we choose sufficiently small $r$ to have
        \[\CC_*\CC_0\sqrt{\CC_1}r^{\frac12-p}\le \frac{1}{8}.\]
        With these choices, from \eqref{coupling29}, \eqref{coupling31}, \eqref{coupling32}, it follows that for $d(x,x')\le r$,
        \begin{align}
            \label{coupling36}
            \int_{\bfH}\!W(y)d(y,y')^p\mu_{\bfx}(\ddd y,\ddd y')\le \frac{1}{4}W(x)d(x,x')^p.
        \end{align}

        \noindent\textbf{Step I\!V.} Now we construct the coupling. Define $\mathbf{\Omega}:=\bfH^{\Z_+}$ with $\bfH:=H\times H$, and
        \[\bfX_n: \mathbf\Omega \to \bfH,\qquad \omega=(\omega_0,\omega_1,\ldots)\mapsto \omega_n.\]
        Let $\FF:=\bigotimes_{n\ge0}\BB(\bfH)$ and $\{\FF_n\}_{n\ge 0}$ be the natural filtration associated with $\{\bfX_n\}_{n\ge 0}$. Define the one-step transition kernels via the following weighted average
        \begin{align}
            \label{coupling37}\PP_{\bfx}\{\bfX_1\in\cdot\}:=(1-d(x,x'))\mu_{\bfx}(\cdot)+d(x,x')\PP_x\otimes \PP_{x'}\{\bfX_1\in \cdot\},
        \end{align}
        where $\PP_x$, $\PP_{x'}$ denote the laws of the Markov chains generated by \eqref{MT0} and issued from $x,x'$, respectively. By the Kolmogorov--Chapman relation and the Kolmogorov extension theorem, this gives the desired probability measure $\PP_{\bfx}$. Moreover, \eqref{coupling23} is a direct consequence of \eqref{coupling37}, and by construction, $(\bfX_n,\PP_{\bfx})$ is a coupling of two copies of $(X_n,\PP_x)$. Therefore, it remains to establish \eqref{coupling22}. Indeed, by \eqref{coupling24} and using $d(\cdot,\cdot)\le 1$, one has 
        \begin{align*}
            \E_{\PP_{x}\otimes \PP_{x'}}\big(W(X_1)d(X_1,X_1')^p\big)\le \CC_*\E_x V(X_1)^{\frac{1}{2}} \le \CC_*\CC_0 V(x)^{\frac{\theta}{2}},
        \end{align*}
        which implies 
        \begin{align*}
            \E_{\bfx} \big(W(X_1)d(X_1,X_1')^p\big)&\le \frac{1}{4}W(x)d(x,x')^p (1-d(x,x'))+\CC_*\CC_0 V(x)^{\frac{\theta}{2}}d(x,x')\\&\le \left(\frac{1}{4}+\CC_*\CC_0 r^{1-p}\right)W(x)d(x,x')^p.
        \end{align*}
        Hence, by shrinking $r>0$ if necessary, one gets \eqref{coupling22}.
    \end{proof}
    \subsection{Proof of Theorem \ref{MT}}
    In this subsection, we prove Theorem \ref{MT} by verifying the following abstract criterion which is a version of Theorem 3.1.7 in \cite{KS12}.
    \begin{prop}
        \label{prop_coupling_criterion} Let $(X_n,\PP_x)$ be a family of Feller Markov processes valued in a separable Hilbert space $H$. Suppose that there is a Markovian coupling $(\bfX_n,\PP_\bfx)$ of two copies of $(X_n,\PP_x)$ satisfying the following conditions.
        \begin{enumerate}
            \item \textbf{Recurrence.} There is a constant $\delta_0>0$, a closed set $B\subset H$, a point $x_*\in H$, and a Borel function $g: H\to[1,\infty)$ satisfying
            \begin{align}\label{PMT0}
            \sup_{n\ge 0}\E_{x_*}g(X_n)<\infty,
            \end{align}
            and 
            \[\E_{\bfx}e^{\delta_0\tau}\le g(x)+g(x'),\qquad \forall \bfx=(x,x')\in \bfH:=H\times H,\]
            where 
            \[\tau:=\inf\{n\ge 0|\bfX_n\in\bfB\},\qquad \bfB:=B\times B.\]
            \item \textbf{Exponential squeezing.} There are constants $\delta_1,\delta_2,C,\beta,r>0$ and $q>1$ such that for any $\bfx\in\bfB$, it follows that
            \begin{align}
                \label{PMT2}\E_{\bfx}\big(\I_{\{\sigma<\infty\}}e^{\delta_1\sigma}\big)\le C,
            \end{align}
            and
            \begin{align}
                \label{PMT1}\PP_{\bfx}\{\sigma=\infty\}\ge \delta_2,
            \end{align}
            and 
            \begin{align}
                \label{PMT3}\E_{\bfx}\big(\I_{\{\sigma<\infty\}}\big(g(X_{\sigma})+g(X'_{\sigma})\big)^q\big)\le C,
            \end{align}
            where 
            \[\sigma:=\inf\{n\ge 0|\|X_n-X_n'\|\ge re^{-\beta n}\},\]
            and $X_n,X_n'$ denote the first and second components of $\bfX_n$, respectively.
        \end{enumerate}
        Then, $(X_n,\PP_x)$ has a unique invariant measure $\mu\in \PPPP(H)$. Moreover, there is a constant $\kappa>0$ such that 
        \begin{align}
            \label{PMT3-1}\|\DDD(X_n)-\mu\|^*_{\lip(H)}\lesssim e^{-\kappa n}g(x),\qquad \forall n\ge0
        \end{align}
        for any $\{X_n\}_{n\ge0}$ issued from $x\in H$.
    \end{prop}
    We postpone the proof of the above proposition to Appendix \ref{proof_of_criterion}, as it is similar to that of Theorem 3.1.7 in \cite{KS12}. Now it remains to verify the recurrence and exponential squeezing conditions, which is carried out in the next two parts.
    
    \subsubsection{Recurrence}
    Let $(\bfX_n,\PP_\bfx)$ be the coupling constructed in Proposition \ref{prop_coupling}. To verify the recurrence property for $(\bfX_n,\PP_\bfx)$, we first prove the accessibility of a neighborhood of $\hat x$ from bounded sets for $(X_n,\PP_x)$.
    \begin{prop}
        \label{prop_irreducibility_1} For any $\RR,\rr>0$, there is an integer $N\ge 1$ and a constant $\bfp_0>0$ such that 
        \begin{align}
            \label{PMT4}
            \inf_{x\in \overline{B_H(\RR)}}\PP_x\{X_N\in B_H(\hat x,\rr)\}\ge \bfp_0,
        \end{align}
        where $\hat x$ is the point given in the hypothesis \eqref{hyp:controllability}.
    \end{prop}
    \begin{proof} Let $B_E\subset E$ be a sufficiently large ball satisfying $\ell(B_E)>0$ and define
    \[K:=\overline{S(\overline{B_H(\RR)}\times B_E)}.\]
    Due to the hypothesis \eqref{hyp:compactness}, $K$ is compact and thus bounded. Then, an application of the hypothesis \eqref{hyp:controllability} yields an integer $m=m(\rr,K)$ such that for any $x\in K$, there are controls $\eta_1,\ldots,\eta_m\in \supp\ell$ satisfying 
    \[\|S_m(x;\eta_1,\ldots,\eta_m)-\hat x\|\le \frac{\rr}{2}.\]
    By the continuity of $S$ given in \eqref{hyp:regularity}, there are neighborhoods $U_1,\ldots, U_m$ of $\eta_1,\ldots,\eta_m$ such that 
    \[S_m(x;\zeta_1,\ldots,\zeta_m)\in B_H(\hat x,\rr)\]
    for any $\zeta_j\in U_j$ and $j=1,\ldots,m$. As $\eta_1,\ldots,\eta_m\in \supp\ell$, it follows that 
    \begin{align}
        \label{PMT5}\PP_x\{X_m\in B_H(\hat x,\rr)\}\ge \Pi_{j=1}^m\ell(U_j)>0,\qquad \forall x\in K.
    \end{align}
    On the other hand, the hypothesis \eqref{hyp:regularity} ensures the Feller property of $(X_n,\PP_x)$, which, combined with the Portmanteau theorem, implies the lower semi-continuity of 
    \[x\mapsto \PP_x\{X_m\in B_H(\hat x,\rr)\}.\]
    This, together with the compactness of $K$ and \eqref{PMT5}, leads to
    \[\inf_{x\in K} \PP_x\{X_m\in B_H(\hat x,\rr)\}>0.\]
    Finally, by combining the above estimate with the Markov property, for any $x\in \overline{B_H(\RR)}$, one has 
    \begin{align*}
        \PP_x\{X_{m+1}\in B_H(\hat x,\rr)\}&\ge \E_x\big(\I_K(X_1) \PP_{X_1}\{X_m\in B_H(\hat x,\rr)\}\big)\\&\ge \PP_x\{X_1\in K\}\inf_{x\in K} \PP_x\{X_m\in B_H(\hat x,\rr)\}\\&\ge \ell(B_E)\inf_{x\in K} \PP_x\{X_m\in B_H(\hat x,\rr)\}=:\bfp_0.
    \end{align*}
    By taking infimum in $x$, one gets \eqref{PMT4}.
    \end{proof}
    Next, we establish the corresponding result for the coupling $(\bfX_n,\PP_\bfx)$.
    \begin{prop}
        \label{prop_irreducibility_2} For any $\RR,\rr>0$, there is an integer $N\ge 1$ and $\bfp_1>0$ such that 
        \begin{align}
            \label{PMT6}
            \inf_{x,x'\in \overline{B_H(\RR)}}\PP_{\bfx}\{\bfX_N\in \bfB \}\ge \bfp_1,
        \end{align}
        where $\bfB:=B_H(\hat x,\rr)\times B_H(\hat x,\rr)$ and $\hat x$ is the point given in the hypothesis \eqref{hyp:controllability}.
    \end{prop}
    \begin{proof}\textbf{Step I.} Let the constants $p,r\in (0,1)$, $\CC\ge 1$, and the Borel function $W$ be given in Proposition \ref{prop_coupling}. Define 
    \[p_n(x):=\PP_x\{X_n\in B_H(\hat x,\rr/2)\},\qquad q_n(\bfx):=\PP_{\bfx}\{\bfX_n\in\bfB\}.\]
    By applying Proposition \ref{prop_irreducibility_1}, there is an integer $N\ge 1$ and $\bfp_0>0$ such that 
    \begin{align}
        \label{PMT7}
        \inf_{x\in \overline{B_H(\RR)}}p_N(x)\ge \bfp_0.
    \end{align}
    We first derive a rough lower bound for $q_n(\bfx)$. Fix $a\in (0,\min\{r,\rr/2\})$. We claim that 
    \begin{align}
        \label{PMT8}
        \E_{\bfx}\big(1\wedge\big(a^{-p}d(X_1,X_1')^pW(X_1)\big)\big)\le 1\wedge\big(a^{-p}d(x,x')^pW(x)\big),\qquad \forall \bfx\in \bfH.
    \end{align}
    Indeed, it suffices to consider the case when $a^{-p}d(x,x')^pW(x)<1$. Since 
    \[W(x)\ge V(x)^{\frac{1}{2}}\ge 1,\]
    one has $d(x,x')<a<r$ in this case. Then, an application of \eqref{coupling22} yields
    \begin{align*}\E_{\bfx}\big(1\wedge\big(a^{-p}d(X_1,X_1')^pW(X_1)\big)\big)\le a^{-p}\E_{\bfx}(d(X_1,X_1')^pW(X_1))\le \frac{a^{-p}d(x,x')^p W(x)}{2} 
    \end{align*}
    and thus \eqref{PMT8}. Consequently, by the Chebyshev inequality and iterating \eqref{PMT8}, it follows
    \begin{align}\label{PMT9}
        \PP_{\bfx}\{d(X_n,X_n')\ge a\} \le \E_{\bfx}\big(1\wedge\big(a^{-p}d(X_n,X_n')^pW(X_n)\big)\big)\le a^{-p}d(x,x')^pW(x).
    \end{align}
    On the other hand, since $a<\rr/2$, one has 
    \[\{X_n\in B_H(\hat x,\rr/2)\}\mcap \{d(X_n,X_n')< a\}\subset \{\bfX_n\in\bfB\}.\]
    Together with \eqref{PMT9}, this leads to
    \begin{align}
        \label{PMT10}q_n(\bfx)&\ge \PP_{x}\{X_n\in B_H(\hat x,\rr/2)\}- \PP_{\bfx}\{d(X_n,X_n')\ge a\} \notag\\&\ge p_n(x)- a^{-p}d(x,x')^pW(x).
    \end{align}
    
    \noindent\textbf{Step I\!I.} Applying \eqref{MT5} and \eqref{coupling21} gives 
    \begin{align}
        \label{PMT11}\E_{x}W(X_1)\le \CC (\E_x V(X_1))^{\frac12}\le \sqrt{C}\CC V(x)^{\frac{\theta}{2}}\le \CC_2 W(x)
    \end{align}
    for some positive constant $\CC_2\ge 1$. We claim that for any $\epsilon\in(0,a)$, $n\ge 0$, and $\bfx\in\bfH$, it follows
    \begin{align}
        \label{PMT12}
        q_n(\bfx)\ge \epsilon^n\big(p_n(x)p_n(x')-\CC_2^na^{-p}\epsilon^pW(x)\big).
    \end{align}
    Indeed, for $n=0$, one has 
    \[q_0(\bfx)=\I_{B_H(\hat x,\rr)}(x)\I_{B_H(\hat x,\rr)}(x')\ge p_0(x)p_0(x').\]
    By induction, suppose that \eqref{PMT12} holds for $n$. We distinguish between two cases.

    \noindent\textit{Case I.} If $d(x,x')>\epsilon$, then by the Markov property combined with \eqref{coupling23}, \eqref{PMT12} and the Kolmogorov--Chapman relation, one has 
    \begin{align}\label{PMT13}
        q_{n+1}(\bfx)&=\E_{\bfx}q_n(\bfX_1)\ge d(x,x')\E_{\PP_x\otimes \PP_{x'}}(q_n(\bfX_1))\notag\\&\ge\epsilon^{n+1} \big( p_{n+1}(x)p_{n+1}(x')-\CC_2^{n+1}a^{-p}\epsilon^pW(x)\big) 
    \end{align}

    \noindent\textit{Case I\!I.} If $d(x,x')\le \epsilon$, then we apply \eqref{PMT10} combined with the trivial bounds $p_{n+1}(x')\le 1$ and $q_{n+1}(\bfx)\ge 0$ to get
    \begin{align*}q_{n+1}(\bfx)&\ge  \big(p_{n+1}(x)p_{n+1}(x')- a^{-p}\epsilon^pW(x)\big)\vee 0\notag\\& \ge \epsilon^{n+1} \big( p_{n+1}(x)p_{n+1}(x')-\CC_2^{n+1}a^{-p}\epsilon^pW(x)\big)
    \end{align*}
    Together with \eqref{PMT13}, this verifies \eqref{PMT12}.

    \noindent\textbf{Step I\!I\!I.} Now we are in a position to prove \eqref{PMT6}. By applying \eqref{PMT7} and \eqref{PMT12}, one has  
    \begin{align*}
        \inf_{x,x'\in \overline{B_H(\RR)}}q_N(\bfx)\ge \epsilon^N \left(\bfp_0^2- \CC_2^N a^{-p}\epsilon^p \sup_{x\in \overline{B_{H}(\RR)}}W(x)\right)
    \end{align*}
    Since $\sup_{x\in \overline{B_{H}(\RR)}}W(x)<\infty$, by choosing $\epsilon>0$ sufficiently small, we obtain \eqref{PMT6}.
    \end{proof}
    Finally, we combine Proposition \ref{prop_irreducibility_2} and the Lyapunov structure of $(X_n,\PP_x)$ to verify the recurrence property.
    \begin{prop}\label{prop_recurrence}
        For any $\rr>0$, there are constants $\delta>0$ and $\CC_{\rec}\ge 1$ depending only on $\rr$ such that the Borel function 
        \[g(x):=\CC_{\rec}(1+\log V(x))\]
        satisfies
        \begin{align}
            \label{PMT14} \sup_{n\ge 0}\E_{\hat x} g(X_n)<\infty,
        \end{align}
        and 
        \begin{align}
            \label{PMT15}\E_{\bfx} e^{\delta \tau}\le g(x)+g(x'),\qquad \forall \bfx\in \bfH.
        \end{align}
        Here, 
        \[\tau:=\inf\{n\ge 0|\bfX_n\in\bfB\},\qquad \bfB:=\overline{B_H(\hat x,\rr)}\times \overline{B_H(\hat x,\rr)}\] 
        with $\hat x$ specified in \eqref{hyp:controllability}. 
    \end{prop}
    \begin{proof} \textbf{Step I.} Define the function
    \[F(x):=1+\log V(x).\]
    By \eqref{MT5} and the Jensen inequality, it follows that 
    \begin{align}
        \label{PMT16}\E_x F(X_1)\le 1+\log \E_xV(X_1)\le \theta F(x)+C,\qquad \forall x\in H
    \end{align}
    with some constant $C>0$. Together with the Markov property, this implies 
    \[\E_x F(X_n)\le \theta^n F(x)+\frac{C}{1-\theta}.\qquad \forall n\ge 0,\ x\in H,\]
    and thus verifies \eqref{PMT14}. 
    
    \noindent\textbf{Step I\!I.} For $\bfF(\bfx):=F(x)+F(x'),$ an application of \eqref{PMT16} yields
    \begin{align*}
        \E_{\bfx} \bfF(\bfX_1)\le \theta \bfF(\bfx)+2C, \qquad \forall \bfx\in \bfH.
    \end{align*}
    Since $F(x)\to+\infty$, as $\|x\|\to\infty$, by choosing $\RR_0>0$ sufficiently large and $\fc\in (\theta,1)$, this implies
    \begin{align}
        \label{PMT17}\E_{\bfx} \bfF(\bfX_1)\le \fc \bfF(\bfx)\qquad\forall \bfx\notin \overline{B_H(\RR_0)}\times \overline{B_H(\RR_0)}.
    \end{align}
    Define the stopping time
    \[\tau':=\inf\{n\ge0 | \bfX_n\in  \overline{B_H(\RR_0)}\times \overline{B_H(\RR_0)}\}.\]
    We claim that $\{\fc^{-(n\wedge\tau')}\bfF(\bfX_{n\wedge\tau'})\}_{n\ge 0}$ is a supermartingale. Indeed, for any $\bfx\in\bfH$ and integer $n\ge0$, by applying \eqref{PMT17}, one has 
    \begin{align*}
        \E_{\bfx}(\fc^{-((n+1)\wedge\tau')}\bfF(\bfX_{(n+1)\wedge\tau'})|\FF_n)&=\E_{\bfx}\big(\I_{\{\tau'\le n\}}\fc^{-(n\wedge\tau')}\bfF(\bfX_{n\wedge\tau'})|\FF_n\big)\\&\quad+\E_{\bfx}\big(\I_{\{\tau'> n\}}\fc^{-(n+1)}\bfF(\bfX_{n+1})|\FF_n\big)\\&=\I_{\{\tau'\le n\}}\fc^{-(n\wedge\tau')}\bfF(\bfX_{n\wedge\tau'})\\&\quad+\I_{\{\tau'> n\}}\fc^{-(n+1)}\E_{\bfx}(\bfF(\bfX_{n+1})|\FF_n)\\&\le\I_{\{\tau'\le n\}}\fc^{-(n\wedge\tau')}\bfF(\bfX_{n\wedge\tau'})+\I_{\{\tau'> n\}}\fc^{-n}\bfF(\bfX_{n})\\&=\fc^{-(n\wedge\tau')}\bfF(\bfX_{n\wedge\tau'}).
    \end{align*}
    This, together with applying the Fatou lemma and setting $\delta_0:=-\log \fc>0$, implies 
    \begin{align}
        \label{PMT18}
        \E_{\bfx} e^{\delta_0\tau'}\le \liminf_{n\to\infty} \E_{\bfx} \fc^{-(n\wedge\tau')} \bfF(\bfX_{n\wedge\tau'})\le \bfF(\bfx),\qquad\forall \bfx\in\bfH.
    \end{align}

    \noindent\textbf{Step I\!I\!I.} Fix arbitrary $\rr>0$. By Proposition \ref{prop_irreducibility_2}, there is an integer $N\ge 1$ and $\bfp_1>0$ such that
    \[\inf_{x,x'\in \overline{B_H(\RR_0)}} \PP_{\bfx}\{\bfX_N\in \bfB\}\ge \bfp_1.\]
    Combining this with \eqref{PMT16}, \eqref{PMT18}, and Steps 2--4 in the proof of Proposition 3.3 in \cite{Shi08}, we obtain \eqref{PMT15}.
    \end{proof}
    
    \subsubsection{Exponential squeezing}
    Next, we turn to the verification of the exponential squeezing property for $(\bfX_n,\PP_{\bfx})$.
    \begin{prop}\label{prop_squeezing}
        There are constants $\delta_1,\CC_{\sq},\beta>0$ such that the following statements hold. For any $\epsilon\in (0,1)$, there is a constant $\rr\in (0,1)$ such that for any $\bfx\in \bfB:=\overline{B_H(\hat x,\rr)}\times \overline{B_H(\hat x,\rr)}$ and $q>1$,
        \begin{align}
            \label{PMT19}\E_{\bfx}\big(\I_{\{\sigma<\infty\}}e^{\delta_1\sigma}\big)\le \CC_{\sq},
        \end{align}
        and
        \begin{align}
            \label{PMT20}\PP_{\bfx}\{\sigma=\infty\}\ge 1-\epsilon,
        \end{align}
        and
        \begin{align}
        \label{PMT21}\E_{\bfx}\big(\I_{\{\sigma<\infty\}}\big(g(X_{\sigma})+g(X'_{\sigma})\big)^q\big)\le \CC_{q}.
        \end{align}
        Here, $\hat x$ is given in \eqref{hyp:controllability}, $g$ is defined in Proposition \ref{prop_recurrence}, $\CC_q$ depends only on $q,\rr$,
        \[\sigma:=\inf\{n\ge 0|\|X_n-X_n'\|\ge re^{-\beta n}\},\]
        and $r$ is the constant indicated in Proposition \ref{prop_coupling}.
    \end{prop}
    \begin{proof}
        \textbf{Step I.} Let the constants $p,r\in (0,1)$ and the Borel function $W:H\to[1,\infty)$ be given in Proposition \ref{prop_coupling}. We claim that there exists a positive constant $\delta_1$ such that
        \begin{align}
            \label{PMT22}
            \E_{\bfx}\big(\I_{\{\sigma<\infty\}}e^{\delta_1\sigma}\big)\le r^{-p}d(x,x')^pW(x),\qquad\forall \bfx\in \bfH.
        \end{align}
        Indeed, by the Markov property and \eqref{coupling22}, the process $\{2^{n\wedge \sigma}W(X_{n\wedge\sigma})d(X_{n\wedge\sigma},X'_{n\wedge\sigma})^p\}_{n\ge 0}$ is a supermartingale. Together with the Fatou lemma and the fact 
        \[W(X_\sigma)d(X_{\sigma},X_\sigma')^p\ge r^pe^{-p \beta \sigma},\]
        this implies that
        \begin{align*}
            r^p\E_{\bfx}\big(\I_{\{\sigma<\infty\}}e^{(\log2-p\beta)\sigma}\big)&\le \liminf_{n\to\infty}\E_{\bfx}\big(2^{n\wedge\sigma}W(X_{n\wedge\sigma})d(X_{n\wedge\sigma},X'_{n\wedge\sigma})^p\big)\\&\le W(x)d(x,x')^p.
        \end{align*}
        By setting $\delta_1:=\log2-p\beta$ with $\beta>0$ sufficiently small, the claimed result \eqref{PMT22} holds. As a result, one gets
        \begin{align*}
            \sup_{\bfx\in \bfB}\E_{\bfx}\big(\I_{\{\sigma<\infty\}}e^{\delta_1\sigma}\big)\le r^{-p} \sup_{x\in \overline{B_H(\hat x,1)}}W(x)<\infty,
        \end{align*}
        which verifies \eqref{PMT19}. Moreover, by applying \eqref{PMT22}, it follows that 
        \begin{align}\label{PMT23}
            \sup_{\bfx\in \bfB}\PP_{\bfx}\{\sigma<\infty\}\le \sup_{\bfx\in \bfB}\E_{\bfx}\big(\I_{\{\sigma<\infty\}}e^{\delta_1\sigma}\big)\le \left(\frac{2\rr}{r}\right)^p  \sup_{x\in \overline{B_H(\hat x,1)}}W(x).
        \end{align}
        Choosing $\rr>0$ sufficiently small so that 
        \[ \left(\frac{2\rr}{r}\right)^p  \sup_{x\in \overline{B_H(\hat x,1)}}W(x)\le\epsilon\]
        leads to \eqref{PMT20}.

        \noindent\textbf{Step I\!I.} Fix arbitrary $q>1.$ Notice that by applying \eqref{MT5}, there is a constant $C>1$ such that
        \begin{align*}
            \E_{x} V(X_{n})\le C^n V(x),\qquad \forall n\ge0,\ x\in H.
        \end{align*}
        Together with the Jensen inequality, for any $\varepsilon\in(0,1)$, this implies 
        \[\E_xg(X_n)^{2q}\lesssim_{\varepsilon} \E_x V(X_n)^{\varepsilon}\lesssim_{\varepsilon} (\E_x V(X_n))^\varepsilon\lesssim_\varepsilon C^{n\varepsilon} V(x)^\varepsilon.\]
        Consequently, one has 
        \begin{align}\label{PMT24}
            \sup_{\bfx\in \bfB}\E_{\bfx}\big(g(X_n)+g(X_n')\big)^{2q}\lesssim_\varepsilon C^{n\varepsilon}\sup_{x\in\overline{B_H(\hat x,1)}} V(x)^\varepsilon.
        \end{align}
        On the other hand, estimate \eqref{PMT23} gives
        \[\sup_{\bfx\in \bfB}\PP_{\bfx}\{\sigma=n\}\le e^{-\delta_1n}\sup_{\bfx\in \bfB}\E_{\bfx}\big(\I_{\{\sigma<\infty\}} e^{\delta_1\sigma}\big)\le e^{-\delta_1n}.\]
        Combining this with \eqref{PMT24} and choosing $\varepsilon=\frac12\wedge\frac{\delta_1}{2\log C}$ lead to
        \begin{align*}
            \E_{\bfx}\big(\I_{\{\sigma<\infty\}}\big(g(X_{\sigma})+g(X'_{\sigma})\big)^q\big)&\le \ssum_{n\ge 0} \PP_{\bfx}\{\sigma=n\}^{\frac{1}{2}}\left(\E_{\bfx}\big(g(X_n)+g(X_n')\big)^{2q}\right)^{\frac{1}{2}}\\&\lesssim\left(\ssum_{n\ge 0}e^{-\frac{\delta_1 }{4}n}\right)\sup_{x\in\overline{B_H(\hat x,1)}} V(x)^{\frac{\delta_1}{4\log C}}\\&\lesssim\sup_{x\in\overline{B_H(\hat x,1)}} V(x)^{\frac{\delta_1}{4\log C}}.
        \end{align*}
        This verifies \eqref{PMT21} and thus completes the proof.
    \end{proof}
    Applying Proposition~\ref{prop_squeezing} with $\epsilon=\frac12$ and Proposition~\ref{prop_recurrence} with $\rr$ indicated in Proposition~\ref{prop_squeezing}, the recurrence and exponential squeezing conditions required in Proposition~\ref{prop_coupling_criterion} hold for the coupling $(\bfX_n,\PP_{\bfx})$. This establishes the existence and uniqueness of an invariant measure $\mu$ for $(X_n,\PP_x)$. Moreover, there is a constant $\kappa$ such that
    \begin{align}
        \label{PMT25}\|\DDD(X_n)-\mu\|^*_{\lip(H)}\lesssim e^{-\kappa n}(1+\log V(x)),\qquad \forall n\ge 0,\ x\in H.
    \end{align}
    As a direct consequence, the convergence estimate \eqref{MT6} with $s>1$ holds. On the other hand, the case $s\in (0,1)$ can be obtained by interpolation between \eqref{PMT25} and the trivial bound
    \[\|\DDD(X_n)-\mu\|^*_{\lip(H)}\le 2.\]
    It remains to show $\langle V,\mu\rangle<\infty$. Notice that from \eqref{MT5}, one has
    \[\E_xV(X_1)\le \frac12V(x)+C,\qquad\forall x\in H\]
    for some constant $C>0$. Let $V_n:=V\wedge n$. Then, by invariance and the above estimate, it follows
    \begin{align*}
        0=\int_H\E_x \big(V_n(X_1)-V_n(x)\big)\mu(\ddd x)\le \int_{\{V\le n\}}\left(C-\frac{1}{2}V(x)\right)\mu(\ddd x).
    \end{align*}
    By sending $n\to\infty$, we get $\langle V,\mu\rangle<\infty$. This completes the proof of Theorem \ref{MT}.

\section{Application to 2D Navier--Stokes equation with localized degenerate noise}
\label{applicationI}
We turn to the application of Theorem \ref{MT} to the 2D stochastic NS equation \eqref{Intro1}. The main result of this section is stated in Theorem \ref{theorem_ns}.

\subsection{Basic setting}
Fix a non-empty open set $\OO\subset D$. Denote by $\Pi$ the usual Leray projection and define
\begin{align}
    \label{NS0}L:=-\Pi\Delta,\qquad B(u):=B(u,u),\qquad B(u,v):=\Pi(u\cdot \nabla )v.
\end{align}
Under the above notations, equation \eqref{Intro1} is understood as an abstract evolutionary equation 
\begin{align}
    \label{NS1}u(t)+\int_0^t \big(B(u(s))+\nu Lu(s)\big)\ddd s=u+\eta^*(t),\quad \eta^*(t):=\int_0^t\zeta(s)\ddd s, \quad u(0)=u
\end{align}
in the phase space $H:=L^2_\sigma$ which is defined in \eqref{Intro7}. The noise $\eta^*$ is given by 
\begin{align}
    \label{NS2}\eta^*(t)=\ssum_{j=1}^N \ssum_{k=1}^\infty b_j\xi_{kj} e_j(\II^{l+1}h_k)(t),\qquad t\in[0,1],
\end{align}
where $\{\xi_{kj}\}_{k,j}$ is a family of independent random variables such that the random sequences $\{\xi_{k1}\}_{k\ge 1},\ldots,\{\xi_{kN}\}_{k\ge 1}$ are identically distributed and satisfy \eqref{Intro5} and \eqref{Intro6}. Introduce 
\[V:=H^1_0\mcap H,\qquad H_{N}:=\Span\{e_1,\ldots, e_{N}\},\qquad E:=\{\eta\in C([0,1];H_{N})| \eta(0)=0\}\]
with the spatial profiles $e_1\ldots,e_{N}\in C^\infty_c(\OO;\R^2)\cap H$ to be constructed in Proposition \ref{prop_saturating_ns}. The above spaces are equipped with the following norms
\[\|v\|_V:=\|\nabla v\|, \qquad \|v\|_{H_N}:=\|v\|,\ \qquad \|v\|_E:=\sup_{t\in [0,1]}\|v(t)\|.\]
Here and in what follows, we denote the usual $L^2$-norm and inner product by $\|\cdot \|$ and $\langle\cdot,\cdot\rangle$, respectively. Define the solution map
\begin{align}
    \label{NS3-0}S:H\times E\to H,\qquad (u,\eta)\mapsto u(1), 
\end{align}
where $u(1)$ is the solution of \eqref{NS1} at time $t=1$ with the initial data and profile of the noise given by $u,\eta$, respectively. Denote by $(u_n,\PP_u)$ the Markov chain generated by
\[u_{n+1}=S(u_n,\eta_{n+1}).\]
Here, the noises $\{\eta_n\}_{n\ge 1}$ are independent and identically distributed as $\eta^*$ given in \eqref{NS2}.

\subsection{Construction of spatially localized forcing modes}
\label{saturation}
In this subsection, we construct spatially localized vector fields $e_1,\ldots,e_N$ such that the space $H_N$ satisfies a local saturating condition \eqref{NS3}. Let $F_0\subset C^\infty_c(\OO;\R^2)\cap H$ be a finite-dimensional linear space. Define recursively
\begin{align}
    \label{NS2-0}F_{n+1}:=F_n+\big(\Span\{\TT_vu| v\in F_0, u\in F_n\}\cap D(L)\big),
\end{align}
where $D(L):=H^2\cap V$ and
\begin{align}\label{NS2-1}
    \TT_vu:=B(v,u)+B(u,v).
\end{align}
Let $\GG\Subset\OO$ be an open ball. The space $F_0$ is said to be locally saturating in $\GG$, if 
\begin{align}
    \label{NS3}\big\{\nabla^\perp \varphi| \varphi\in C^\infty_c(\GG)\big\}\subset \overline{\mcup_{n\ge 0}F_n}^H.
\end{align}
Let $P_j$ denote the space of all polynomials in two variables of total degree at most $j$. The main result of this subsection is presented below.
\begin{prop}\label{prop_saturating_ns}
    Let $\GG_0$ and $\GG$ be two open balls such that $\GG_0\Subset\GG\Subset\OO$. Suppose that $F_0$ is a finite-dimensional linear space satisfying
    \[\{v=\nabla^\perp (\rho \pp)+\nabla^\perp\dive (\rho \fq_1,\rho \fq_2)|  \pp\in P_5,\ \fq_1,\fq_2\in P_2\}\subset F_0,\]
    where $\rho\in C^\infty_c(\OO)$ is a function satisfying
    \begin{align}
        \label{NS100}\rho\equiv 1\mbox{ in $\GG_0$},\qquad \rho>0\mbox{ in $\GG$},\qquad \rho=0\mbox{ in $\GG^c$}.
    \end{align}
    Then, $F_0$ is locally saturating in $\GG$. In particular, one can choose $F_0$ so that it admits a basis consisting of $33$ vector fields $e_1,\ldots,e_{33}\in C_c^\infty(\OO;\R^2)\cap H$.
\end{prop}
To establish the above result, we need the following lemma whose proof is postponed to the end of this subsection.
\begin{lemma}\label{lemma_saturating_ns}
Let $\fm_1,\ldots, \fm_{12}$ denote the standard monomial basis of $P_2\times P_2$. For any $j=1,2$ and functions $f,g\in C^\infty_c(\OO)$, there are polynomials $\fq_1,\ldots,\fq_{12}\in P_2$ such that
\begin{align}
    \label{NS3-1}\nabla^\perp \partial_j(fg)=\ssum_{k=1}^{12}\TT_{\nabla^\perp (f\fq_k)}\nabla^\perp\dive (g \fm_k).
\end{align}
\end{lemma}
\begin{proof}[Proof of Proposition \ref{prop_saturating_ns}]\textbf{Step I.} We claim that
\begin{align}
    \label{NS4}\nabla^{\perp}\partial_j(\rho^n\pp)\in F_{n-1}
\end{align}
for any integer $n\ge 1$, polynomial $\pp\in P_{n+1}$, and $j=1,2$. To see this, we use an induction argument. The case $n=1$ holds, due to the definition of $F_0$. Suppose that \eqref{NS4} holds for some integer $n\ge 1$. We aim to establish \eqref{NS4} with $n$ replaced by $n+1$. Indeed, by linearity, it suffices to consider the case when $\pp\in P_{n+2}$ is a monomial. Notice that there are monomials $\pp_1\in P_3$ and $\pp_2\in P_{n-1}$ such that $\pp=\pp_1\pp_2$. Then, an application of Lemma \ref{lemma_saturating_ns} with $f:=\rho\pp_1$ and $g:=\rho^n\pp_2$ yields the existence of polynomials $\fq_1,\ldots,\fq_{12}\in P_{2}$ such that
\[\nabla^{\perp}\partial_j(\rho^{n+1}\pp)=\ssum_{k=1}^{12}\TT_{\nabla^\perp (\rho\pp_1 \fq_k)}\nabla^\perp\dive (\rho^n \pp_2\fm_k).\]
Here, due to the induction hypothesis and the definition of $F_0$, it follows that
\[\nabla^\perp\dive (\rho^n \pp_2\fm_k)=\nabla^\perp\partial_1(\rho^n \pp_2\fm_{k1})+\nabla^\perp\partial_2(\rho^n \pp_2\fm_{k2})\in F_{n-1}\]
and $\nabla^\perp (\rho\pp_1 \fq_k)\in F_0$. Since
\[\nabla^{\perp}\partial_j(\rho^{n+1}\pp)\in D(L),\]
one has $\nabla^{\perp}\partial_j(\rho^{n+1}\pp)\in F_n$ and thus \eqref{NS4} via induction.

\noindent\textbf{Step I\!I.} In this step, we aim to show 
\begin{align}
    \label{NS5}\nabla^\perp\partial_j \psi\in \overline{\mcup_{n\ge 0}F_n}^H,\qquad \forall \psi\in C^\infty_c(\GG),\ j=1,2.
\end{align}
Indeed, notice that $\rho(\supp \psi)\Subset (0,\infty).$ Then, one can choose $\chi\in C_c^\infty((0,\infty))$ such that $\chi\equiv 1$ on $\rho(\supp \psi)$. Extending $\psi$ and $\chi$ by zero, we introduce the function 
\[\Phi(t,z):=
    \begin{cases}
        \chi(t)\psi(t^{-1}z), & t>0,\\
        0, & t\le 0.
    \end{cases}\]
Then, one has $\Phi\in C^\infty_c(\R^3)$ and 
\[\Phi(\rho(x),x\rho(x))=\psi(x),\qquad\forall x\in\overline{D}.\]
Let $K\Subset \R^3$ be a closed box such that $\{(\rho(x),x\rho(x))| x\in \overline{D}\}\subset K$. By the Stone-Weierstrass theorem, the function
$\partial_t^2\partial_{z_1}^2\partial_{z_2}^2\Phi$
can be uniformly approximated on $K$ by polynomials. Hence, there are polynomials $\{\pp_m\}_{m\ge 1}$ in three variables $(t,z)$ such that 
\[\lim_{m\to\infty}\|\pp_m-\Phi\|_{C^2(K)}=0.\]
Together with the chain rule, this implies 
\begin{align}
    \label{NS6}\lim_{m\to\infty}\|\psi_m-\psi\|_{C^2(\overline{ D})}=0,
\end{align}
where $\psi_m(x):=\pp_m(\rho(x),x\rho(x))$. On the other hand, for any $m\ge 1$, notice that
\[\psi_m= \ssum_{l,\alpha}c_{l,\alpha}^{(m)}\rho(x)^{l+|\alpha|}x^\alpha,\]
where, by applying \eqref{NS4}, for any $j=1,2$, it follows
\[\nabla^\perp \partial_j(\rho^{l+|\alpha|}x^\alpha)\in \overline{\mcup_{n\ge 0}F_n}^H.\]
Consequently, one has 
\[\nabla^\perp \partial_j\psi_m\in \overline{\mcup_{n\ge 0}F_n}^H,\]
which, together with \eqref{NS6}, gives \eqref{NS5}.

\noindent\textbf{Step I\!I\!I.} Now we are in a position to conclude the proof. Fix arbitrary $w\in\left(\cup_{n\ge 0}F_n\right)^\perp$. Then, by \eqref{NS5}, one has 
\[\langle w, \nabla^\perp \partial_j\psi\rangle=0,\qquad\forall \psi\in C^\infty_c(\GG),\ j=1,2,\]
which, together with integrating by parts, yields $\curl w\equiv c$ in $\GG$ for some constant $c$. Moreover, by \eqref{NS100}, one has $\rho|_\GG\in H^1_0(\GG)$. Since $\nabla^\perp\rho\in F_0$, by density, it follows
\[0=\langle w,\nabla^\perp \rho\rangle=-\langle\curl w,\rho\rangle =-c \int_\GG \rho(x)\ddd x.\]
Combined with the fact $\rho>0$ in $\GG$, this implies
\begin{align}
    \label{NS7}\curl w=0\qquad \mbox{ in $\GG$}.
\end{align}
Now choose arbitrary $\varphi\in C^\infty_c(\GG)$. It follows that
\[\langle w,\nabla^\perp \varphi\rangle=-\langle\curl w,\varphi\rangle=0.\]
This shows that 
\[\big\{\nabla^\perp \varphi| \varphi\in C^\infty_c(\GG)\big\}\subset \left(\left(\mcup_{n\ge 0}F_n\right)^\perp\right)^\perp=\overline{\mcup_{n\ge 0}F_n}^H.\]
Finally, notice that
\[\dim \{v=\nabla^\perp (\rho \pp)+\nabla^\perp\dive (\rho \fq_1,\rho \fq_2)|  \pp\in P_5,\ \fq_1,\fq_2\in P_2\}\le 33. \]
Enlarge the above space, if necessary, to a $33$-dimensional space by adding vector fields from $\nabla^\perp C_c^\infty(\GG)$. Any basis of the resulting space gives the required profiles.
\end{proof}
As a direct consequence of Proposition~\ref{prop_saturating_ns}, we
obtain the following result, which plays an important role in
the verification of \eqref{hyp:linearized}.

\begin{coro}\label{coro_local_rigidity}
Let $F_0$ be the finite-dimensional space constructed in Proposition~\ref{prop_saturating_ns}.
Suppose that $w\in V\cap F_0^\perp$ satisfies
\begin{align}\label{NS7-1}
    \langle\TT_v u,w\rangle=0,\qquad
    \forall v\in F_0,\ u\in\mcup_{n\ge0}F_n.
\end{align}
Then, $w\equiv c$ in $\GG$ for some constant $c$.
\end{coro}
\begin{proof}
By \eqref{NS7-1} and the definition
\eqref{NS2-0}, it follows that
\[w\in\left(\mcup_{n\ge0}F_n\right)^\perp.\]
Repeating the derivation of \eqref{NS7} then yields $\curl w=0$ in $\GG$. Since $\dive w=0$, the vector field $w$ is harmonic and thus smooth in $\GG$. Moreover, by integrating by parts and applying \eqref{NS7-1}, one has
\begin{align*}
    0=\langle\TT_v u,w\rangle
    =-\langle u,(\nabla w+(\nabla w )^t)v\rangle,
    \qquad
    \forall v\in F_0,\ u\in\mcup_{n\ge0}F_n.
\end{align*}
Together with the local saturating property \eqref{NS3} and the fact that $\nabla w$ is symmetric in $\GG$, this implies
\[\langle\nabla^\perp\psi,(v\cdot\nabla)w\rangle=0,\qquad\forall\psi\in C_c^\infty(\GG),\ v\in F_0.\]
Consequently, for any $v\in F_0$, one has
\begin{align}\label{NS7-3}
    \curl\big((v\cdot\nabla)w\big)=0\qquad\mbox{in $\GG$}.
\end{align}

Now notice that $\nabla^\perp\left(-\frac12\rho x_2^2\right)$ and $ \nabla^\perp(-\rho x_1x_2)$ belong to $ F_0$ and satisfy
\[\nabla^\perp\left(-\frac12\rho x_2^2\right)=(x_2,0),\qquad \nabla^\perp(-\rho x_1x_2)=(x_1,-x_2),\qquad \mbox{on $\GG_0$}.\]
Plugging the above vector fields into \eqref{NS7-3} and using $\curl w=0$ in $\GG$, one gets
\[0=\curl(x_2\partial_1w)=-\partial_1w_1,\qquad\mbox{in $\GG_0$},\]
and
\[0=\curl\big((x_1\partial_1-x_2\partial_2)w\big)=\partial_1w_2+\partial_2w_1,\qquad\mbox{in $\GG_0$}.\]
Consequently, it follows that
\[\nabla w=0\qquad\mbox{in $\GG_0$}.\]
Finally, the analyticity of harmonic functions implies that
$w$ is constant throughout $\GG$. This completes the proof.
\end{proof}
Finally, we turn to the proof of Lemma \ref{lemma_saturating_ns}.
\begin{proof}[Proof of Lemma \ref{lemma_saturating_ns}] We focus on $j=1$, since the other follows exactly in the same way. 

\noindent\textbf{Step I.} Fix arbitrary $f,g\in C^\infty_c(\OO)$. For simplicity, we write
\[\ff_k:=f\fq_k,\qquad d_k:=\dive (g\fm_k).\]
We claim that to prove \eqref{NS3-1}, it suffices to find $\fq_1,\ldots,\fq_{12}\in P_2$ and $\phi\in C^\infty(\overline{D})$ such that 
\begin{align}
    \label{NS8}\ssum_{k=1}^{12}\ff_k\nabla d_k=(0,-fg),\qquad \ssum_{k=1}^{12}\ff_k \nabla^2d_k=\phi I_2.
\end{align}
Indeed, by direct calculation, from \eqref{NS8}, it follows that
\begin{align*}
    \ssum_{k=1}^{12}\nabla \ff_k\otimes \nabla d_k=-\nabla (fg)\otimes (0,1)^t-\phi I_2,
\end{align*}
which implies 
\begin{align*}
    \ssum_{k=1}^{12}(\nabla^\perp\ff_k\otimes \nabla^\perp d_k+\nabla^\perp d_k\otimes \nabla^\perp \ff_k)=\nabla^\perp(fg)\otimes (1,0)^t+(1,0)^t\otimes \nabla^\perp(fg)-2\phi I_2. 
\end{align*}
Since $\dive (\phi I_2)=\nabla \phi$, by taking divergence on both sides of the above identity and then applying the Leray projection, one has
\[\ssum_{k=1}^{12}\TT_{\nabla^\perp \ff_k}\nabla^\perp d_k=\nabla^\perp \partial_1(fg).\]
\textbf{Step I\!I.} To achieve \eqref{NS8}, we introduce an auxiliary function
\[\Lambda(x,y):=\ssum_{k=1}^{12}\ff_k(x)d_k(y),\]
which satisfies 
\begin{align}
    \label{NS9}(\nabla_y \Lambda)(x,x)=\ssum_{k=1}^{12}\ff_k(x)\nabla d_k(x),\qquad (\nabla^2_y\Lambda)(x,x)=\ssum_{k=1}^{12}\ff_k(x)\nabla^2 d_k(x).
\end{align}
Define
\begin{align}\label{NS10}
    \KK(r):=\left(\begin{matrix}
    r_1r_2\\
    -2r_1^2-r_2^2
\end{matrix}\right).
\end{align}
Choose $\fq_1,\ldots,\fq_{12}\in P_2$ such that
\[\KK(y-x)=\ssum_{k=1}^{12}\fq_k(x)\fm_k(y).\]
Then, by the definition of $\ff_k,d_k$, one has 
\[\Lambda(x,y)=f(x)\dive_y\left(g(y)\ssum_{k=1}^{12}\fq_k(x)\fm_k(y) \right)=f(x)\dive_y\left(g(y)\KK(y-x)\right).\]
Setting $r:=y-x$ and using the Taylor expansion, it follows that
\begin{align*}
    \Lambda(x,x+r)
    &=f(x)\nabla g(x+r)\cdot\KK(r)
    +f(x)g(x+r)\dive\KK(r)\\
    &=f(x)g(x)\dive\KK(r)\\
    &\quad+f(x)\nabla g(x)\cdot
    \big(\KK(r)+r\dive\KK(r)\big)+O(|r|^3)\\
    &=-f(x)g(x)r_2
    -2f(x)\partial_2g(x)|r|^2+O(|r|^3).
\end{align*}
Comparing the coefficients in the Taylor expansion and recalling \eqref{NS9}, we obtain \eqref{NS8} with $\phi=-4f\partial_2g$. This completes the proof.
\end{proof}

\subsection{Checking the conditions in Theorem \ref{MT}}
    Now we are in a position to prove Theorem \ref{theorem_ns} by checking the conditions of Theorem \ref{MT}.  Before proceeding, we recall the following product estimates, which shall be frequently used throughout this subsection; we refer to Lemma 2.1 in \cite{Tem95} for a proof. Let 
    \begin{align}
        \label{NS20-6}\TT^*_u v:=-\Pi\big((u\cdot\nabla)v+(\nabla v)^tu\big)
    \end{align}
    denote the formal dual of the operator $\TT_u$ defined in \eqref{NS2-1}. 

\begin{lemma}
    \label{regularity_product} The following product estimates hold.
    \begin{enumerate}
        \item For any $v_1\in D(L)$ and $v_2\in V$, 
        \begin{align}\label{NS20-7}
            \|B(v_1,v_2)\|+\|\TT_{v_1}^*v_2\|
            \lesssim \|v_1\|^{\frac{1}{2}}\|Lv_1\|^{\frac12}\|\nabla v_2\|.
        \end{align}
        \item For any $v_1\in V$ and $v_2\in D(L)$,
        \begin{align}\label{NS20-9}
            \|B(v_1,v_2)\|+\|\TT_{v_1}^*v_2\|
            \lesssim
            \|v_1\|^{\frac12}\|\nabla v_1\|^{\frac12}
            \|\nabla v_2\|^{\frac12}\|Lv_2\|^{\frac12}.
        \end{align}
        \item For any $v_1\in D(L)$ and $v_2\in H$, 
        \begin{align}\label{NS20-8}
            \|\TT_{v_1}v_2\|_{V'}+\|\TT_{v_1}^*v_2\|_{V'}
            \lesssim \|Lv_1\|\|v_2\|.
        \end{align}
        
        \item For any $v_1,v_2\in V$,
        \begin{align}\label{NS16-1}
        \|B(v_1,v_2)\|_{V'}+\|\TT_{v_1}v_2\|_{V'}\lesssim \|v_1\|^{\frac12} \|\nabla v_1\|^{\frac12}\|v_2\|^{\frac12}\|\nabla v_2\|^{\frac12},
        \end{align}
        and 
        \begin{align}
            \label{NS16-3}\|\TT^*_{v_1}v_2\|_{V'}\lesssim \|v_1\|^{\frac12} \|\nabla v_1\|^{\frac12}\|\nabla v_2\|,
        \end{align}
    \end{enumerate}
    Here, $V'$ denotes the dual of the space $V$.
\end{lemma}
Notice that the noise $\eta^*$ given in \eqref{NS2} can be expressed in the form \eqref{B1}. Therefore, an application of Proposition \ref{prop_B1} verifies the decomposability condition \eqref{hyp:decomposability}. The remaining conditions required in Theorem \ref{MT} are established below.
\subsubsection{Regularity, compactness, and controllability to a given point}
First, we verify the hypothesis \eqref{hyp:regularity} required in Theorem \ref{MT}.
\begin{prop}
    The map $S\in C^2(H\times E;H)$ and $S,DS,D^2S$ are bounded on bounded subsets. 
\end{prop}
\begin{proof}\textbf{Step I.} Fix arbitrary $(u,\eta)\in H\times E$. Consider the equation 
\begin{align}
    \label{NS13}\partial_t v+\nu Lv+B(v)=-\nu L\eta-B(v+\eta,\eta)-B(\eta,v),\qquad v(0)=u.
\end{align}
Since $E\subset C([0,1];C^\infty)$, standard energy estimate gives 
\begin{align*}
    \frac{\ddd}{\ddd t}\|v(t)\|^2+\nu\|\nabla v\|^2\lesssim_\nu \|\eta\|_E^2+\|\eta\|^4_E+\|\eta\|_E\|v\|^2,
\end{align*}
which, together with the Gronwall inequality, ensures
\begin{align}
    \label{NS13-2}\sup_{t\in[0,1]}\|v(t)\|^2+\nu\int_0^1\|\nabla v\|^2\ddd t\lesssim_\nu (1+\|u\|^2)\exp(C_\nu\|\eta\|_E).
\end{align}
Consequently, by applying the above estimate and \eqref{NS16-1}, one obtains
\begin{align*}
    \|\partial_t v\|_{L^2(0,1;V')}&\lesssim_\nu \|v+\eta\|_{L^2(0,1;V)}+\|v+\eta\|_{L^\infty(0,1;H)}\|v+\eta\|_{L^2(0,1;V)}\\&\lesssim_\nu (1+\|u\|^2)\exp(C_\nu\|\eta\|_E),
\end{align*}
which, combined with \eqref{NS13-2}, implies 
\begin{align}
    \label{NS13-3}
    \|v\|_{\XXX}\lesssim_\nu (1+\|u\|^2)\exp(C_\nu\|\eta\|_E).
\end{align}
Here, 
\begin{align}
    \label{NS13-1}\XXX:=L^2(0,1;V)\mcap H^1(0,1;V')\hookrightarrow C([0,1];H).
\end{align}
Together with a compactness argument, see Section 2.1.5 in \cite{KS12}, this implies the existence of a unique solution $v(\cdot)$ of \eqref{NS13}. Therefore, \eqref{NS1} has a unique solution $u(\cdot):=v(\cdot)+\eta(\cdot)$ and the map $S$ is well-defined. 

\noindent\textbf{Step I\!I.} In this step, we aim to show that $S\in C^\infty(H\times E; H)$. Define the map
\begin{align*}
    F: \XXX\times H\times E&\to H\times L^2(0,1;V'),\\
    (v,u,\eta)&\mapsto \left(\begin{matrix}
        v(0)-u\\
        \partial_t v+\nu L(v+\eta)+B(v+\eta,v+\eta)
    \end{matrix}\right).
\end{align*}
It is clear that $F$ is a $C^\infty$-map. Moreover, it follows that
\[D_v F(v,u,\eta)w=\left(\begin{matrix}
        w(0)\\
        \partial_t w+\nu Lw+\TT_{v+\eta} w
    \end{matrix}\right),\qquad \forall w\in \XXX.\]
For any fixed $(v,u,\eta)\in \XXX\times H\times E$, we claim that $D_v F(v,u,\eta): \XXX\to H\times L^2(0,1;V')$ is a linear isomorphism. Indeed, notice that $D_v F(v,u,\eta)\in \LL(\XXX; H\times L^2(0,1;V'))$, so it suffices to show the invertibility of $D_v F(v,u,\eta)$. Fix arbitrary $f\in L^2(0,1;V')$, $w_0\in H$, and consider the following equation
\begin{align}
    \label{NS14}\partial_t w+\nu Lw+\TT_{v+\eta} w=f,\qquad w(0)=w_0.
\end{align}
By testing the above equation against $w$ and applying the cancellation property of the convection term and the Ladyzhenskaya inequality, it follows
\begin{align}
    \label{NS15}\frac{\ddd }{\ddd t}\|w\|^2+\nu\|\nabla w\|^2\lesssim_\nu \|\nabla(v+\eta)\|^2\|w\|^2+\|f\|^2_{V'},
\end{align}
which, together with the Gronwall inequality and a standard compactness argument, ensures the unique solvability of \eqref{NS14}. Thus, $D_v F(v,u,\eta): \XXX\to H\times L^2(0,1;V')$ is a linear isomorphism as claimed. 

By the implicit function theorem, see Theorem~1.4 in \cite{AM07}, for each $(u_0,\eta_0)\in H\times E$, there is a neighbourhood $U_0$ of $(u_0,\eta_0)$ and a $C^\infty$-map $\tilde S:U_0\to \XXX$ such that
\[F(\tilde S(u,\eta),u,\eta)=0,\qquad\forall (u,\eta)\in U_0.\]
By the unique solvability of \eqref{NS13}, this local $C^\infty$-map must coincide with the solution map $(u,\eta)\mapsto v(\cdot;u,\eta)$, which implies 
\begin{align}
    \label{NS15-1}\tilde S\in C^\infty(H\times E;\XXX).
\end{align} 
This, together with an application of the embedding 
\[\XXX\hookrightarrow C([0,1];H)\]
leads to $S\in C^\infty(H\times E;H)$.

\noindent\textbf{Step I\!I\!I.} It remains to show the local boundedness of $S,DS,D^2S$. Fix arbitrary $R>0$ and $(u,\eta)\in B_{H\times E}(R)$. The local boundedness of $S$ follows from \eqref{NS13-3} and \eqref{NS13-1}. We turn to the derivative $DS$. Notice that $DS(u,\eta) (u',\eta')=w(1)+\eta'(1)$, where $w(t)$ solves the linearized equation
\begin{align}\label{NS16}\partial_t w+\nu Lw+\TT_{v+\eta} w=-\nu L\eta'-\TT_{v+\eta}\eta',\qquad w(0)=u'.
\end{align}
Applying the energy estimate \eqref{NS15} to the above equation yields
\[\frac{\ddd }{\ddd t}\|w\|^2+\nu\|\nabla w\|^2\lesssim_\nu \|\nabla (v+\eta)\|^2\|w\|^2+\|\nabla \eta'\|^2+\|\TT_{v+\eta}\eta'\|_{V'}^2,\]
which, together with the Gronwall inequality, \eqref{NS16-1}, and \eqref{NS13-3}, leads to
\begin{align}
    \label{NS17}\|w\|_{\XXX}\lesssim_{\nu,R} \|u'\|+\|\eta'\|_E
\end{align}
and thus the local boundedness of $DS$.

Finally, to address $D^2S$, we note that $D^2 S(u,\eta)(u',\eta';u'',\eta'')=\tilde w(1)$ with $\tilde w(t)$ satisfying
\[\partial_t \tilde w+\nu L\tilde w+\TT_{v+\eta} \tilde w=- \TT_{w_1+\eta'}(w_2+\eta''),\qquad \tilde w(0)=0,\]
where $w_1,w_2$ are the solutions of \eqref{NS16} with initial data and profile of the noise given by $(u',\eta')$ and $(u'',\eta'')$, respectively. Repeating the above argument for $DS$ and using \eqref{NS17} give the local boundedness of $D^2S$ and thus complete the proof.
\end{proof}

Next, we turn to the verification of the hypothesis \eqref{hyp:compactness}.

\begin{prop}
    The map $S$ sends each bounded subset to a pre-compact set.
\end{prop}
\begin{proof}
    Fix arbitrary $R>0$ and $(u,\eta)\in B_{H\times E}(R)$. Let $v(\cdot):=u(\cdot)-\eta(\cdot)$, where $u(\cdot)$ is the solution of \eqref{NS1} with the initial data and profile of the noise given by $(u,\eta)$. Notice that $v$ satisfies the forced NS equation \eqref{NS13} with the forcing term given by 
    \begin{align}f:=-\nu L\eta-B(v+\eta,\eta)-B(\eta,v).\label{NS19-5}
    \end{align}
    By applying the standard regularity estimate of the forced NS equation, see Theorem~3.10 in Chapter~3 of \cite{Tem01}, it follows that 
    \begin{align}\label{NS19}
    \sup_{0< t\le 1}t\|\nabla v(t)&\|^2+\int_0^1t\|Lv\|^2\ddd t\notag\\&\lesssim_\nu\big(\|\nabla v\|^2_{L^2(0,1;H)}+\|f\|_{L^2(0,1;H)}^2\big)\exp\left(C_\nu\int_0^1\|v\|^2\|\nabla v\|^2\ddd t\right).
    \end{align}
    Since
    \begin{align}\label{NS19-4}
        \int_0^1\|f(t)\|^2\ddd t\lesssim_\nu \|\eta\|_E^2+\|\eta\|_E^4+\|\eta\|^2_E\left(\int_0^1 \|\nabla v(t)\|^2 \ddd t\right),
    \end{align}
    and 
    \[\int_0^1\|v\|^2\|\nabla v\|^2\ddd t\le \|v\|_{L^\infty(0,1;H)}^2\|\nabla v\|^2_{L^2(0,1;H)},\]
    by combining \eqref{NS13-2} and \eqref{NS19}, one gets
    \begin{align}\label{NS19-3}\sup_{0< t\le 1}t\|\nabla v(t)\|^2+\int_0^1t\|Lv\|^2\ddd t\lesssim_\nu\exp\left(C_\nu(1+\|u\|^4)\exp(C_\nu\|\eta\|_E)\right),\end{align}
    which, together with the compact Sobolev embedding theorem, completes the proof.
\end{proof}

Finally, we show that the map $S$ satisfies the hypothesis \eqref{hyp:controllability}.
\begin{prop}
   The hypothesis \eqref{hyp:controllability} holds with $\hat x=0$ and $\eta_1=\ldots=\eta_m=0$.
\end{prop}
\begin{proof}
    By Proposition \ref{prop_B1}, one has $0\in \supp \DDD(\eta^*)$. On the other hand, standard energy estimate of \eqref{NS1} with zero noise gives 
    \[\|u(t)\|\le e^{-c_\nu t}\|u(0)\|,\qquad\forall t\ge0.\]
    For any $\epsilon,R>0$, by applying the above estimate and choosing $m$ sufficiently large so that $Re^{-c_\nu m}\le\epsilon,$ one gets 
    \[\sup_{\|u\|\le R}\|S_m(u;0,\ldots,0)\|\le \epsilon.\]
    This completes the proof.
\end{proof}

\subsubsection{Approximate controllability of linearized system}
    Let $v(\cdot):=u(\cdot)-\eta(\cdot)$, where $u(\cdot)$ is the solution of \eqref{NS1} with the initial data and profile of the noise given by $(u,\eta)\in H\times E$. To verify the hypothesis \eqref{hyp:linearized}, we need the following higher regularity result for $v(\cdot)$.
\begin{lemma}
    \label{lemma_ns_regularity}Suppose that $u\in H$ and $\eta\in E\cap C^l([0,1];H_N)$ for some integer $l\ge 0$. Then, for any $t_0\in(0,1)$, it follows
    \begin{align}
        \label{NS19-0}
        v(\cdot)\in L^\infty((t_0,1)\times D),
    \end{align}
    and
    \begin{align}
        \label{NS19-1}\partial_t^k v(\cdot)\in \XX(t_0,1):=H^1(t_0,1;H)\cap L^2(t_0,1;D(L)),\qquad\forall k=0,\ldots,l.
    \end{align}
    In particular,
    \begin{align}\label{NS19-2}
        v(\cdot)\in H_{\mathrm{loc}}^{l+1}(0,1;H)
        \cap C^l((0,1);V).
    \end{align}
\end{lemma}
\begin{proof}Notice that by the embedding 
\begin{align}
    \label{NS20-12}H^1(t_0,1;H)\cap L^2(t_0,1;D(L))\hookrightarrow C([t_0,1];V),\qquad \forall t_0\in (0,1),
\end{align}
it suffices to establish \eqref{NS19-0} and \eqref{NS19-1}. We first establish \eqref{NS19-1}. The case $k=0$ is ensured by \eqref{NS19-4}, \eqref{NS19-3}, and Theorem~3.10 in Chapter 3 of \cite{Tem01}. For $1\le k\le l$, we use an induction argument, which is carried out in the following two steps.

\noindent\textbf{Step I.} Let $f$ be the forcing term defined in \eqref{NS19-5}, which appears in the forced NS equation satisfied by $v$. Then, it follows 
\[f=-\nu L\eta-B(\eta)-\TT_\eta v,\qquad \partial_t f=-\nu L\partial_t \eta-\TT_{\partial_t\eta}(v+\eta)-\TT_\eta\partial_tv.\]
Together with \eqref{NS19-1} for $k=0$, the embedding \eqref{NS20-12}, and estimates \eqref{NS20-7}--\eqref{NS20-8}, this yields
\[f\in C([t_0,1];H)\mcap H^1(t_0,1;V'),\qquad \forall t_0\in(0,1).\]
Combining this with Theorem 3.6 in \cite{Tem01} and \eqref{NS19-1} with $k=0$ gives
\begin{align}
    \label{NS20-5}v(\cdot)\in L^\infty(t_0,1;D(L)),\qquad\forall t_0\in(0,1).
\end{align}

\noindent\textbf{Step I\!I.} Suppose that \eqref{NS19-1} holds for all $0\le k'<k$. Fix arbitrary $0<t_0<t_1<1$. Let $\chi$ be a smooth function such that $\chi\equiv 0$ on $[0,t_0]$ and $\chi\equiv 1$ on $[t_1,1]$. By induction hypothesis, one has
\begin{align}
    \label{NS20-3}\fv_k:=\chi\partial_t^k v\in L^2(0,1;H).
\end{align}
From direct calculation, it follows
\begin{align}
    \label{NS20-11}\partial_t\fv_k+\nu L\fv_k=-\TT_{v+\eta} \fv_k+f_k,\qquad \fv_k(0)=0,
\end{align}
where 
\[f_k:=\chi'\partial_t^kv-\chi\left(\nu L\partial_t^k\eta+\TT_{v+\eta}\partial_t^k\eta+\ssum_{j=1}^{k-1}\binom{k}{j}B(\partial_t^j(v+\eta),\partial_t^{k-j}(v+\eta))\right).\]
We use a two-step bootstrap argument to improve the regularity of $\fv_k$.

\noindent \textit{Substep I.} By the induction hypothesis, \eqref{NS20-7}, and \eqref{NS20-5}, one has 
\begin{align}
    \label{NS20-4}f_k\in L^2(0,1;H).
\end{align}
Moreover, by \eqref{NS20-8}, \eqref{NS20-5}, and \eqref{NS20-3}, it follows
\[\TT_{v+\eta} \fv_k\in L^2(0,1;V').\]
This, together with \eqref{NS20-4} and Theorem 1.1 in Chapter 3 of \cite{Tem01}, implies that 
\[\fv_k\in L^2(0,1;V).\]
\noindent\textit{Substep I\!I.} By applying \eqref{NS20-7}, \eqref{NS20-9}, \eqref{NS20-5}, and the above regularity result, one gets
\begin{align}
    \label{NS20-10}\TT_{v+\eta} \fv_k\in L^2(0,1;H),
\end{align}
which, combined with \eqref{NS20-4} and Proposition 1.2 in Chapter 3 of \cite{Tem01} again, gives
\[\fv_k\in L^2(0,1;D(L)).\]
Together with \eqref{NS20-11}--\eqref{NS20-10}, this leads to
\[\fv_k\in \XX(0,1).\]
As $\fv_k$ coincides with $\partial_t^k v$ on $[t_1,1]$, one has $\partial_t^k v\in \XX(t_1,1)$. By induction, this gives \eqref{NS19-1} for all $0\le k\le l$.

\noindent\textbf{Step I\!I\!I.} Finally, we turn to \eqref{NS19-0}. For $l\ge 1$, this estimate is a direct consequence of \eqref{NS20-5} and the Sobolev embedding theorem. Therefore, it suffices to consider the case $l=0$. Notice that $v$ satisfies the following forced Stokes equation
\[\partial_t v+\nu Lv=-B(v+\eta)-\nu L\eta,\qquad v(0)=u,\]
where by \eqref{NS19-1} with $k=0$,
the embedding \eqref{NS20-12}, and the estimate \eqref{NS20-9}, one has
\begin{align*}
    \int_{t_0/2}^1\|B(v+\eta)\|^4\ddd t&\lesssim\int_{t_0/2}^1\|v+\eta\|^2\|\nabla (v+\eta)\|^4\|L(v+\eta)\|^2\ddd t\\
    &\lesssim \sup_{t\in[t_0/2,1]}\|\nabla (v+\eta)(t)\|^6\int_{t_0/2}^1\|L(v+\eta)\|^2\ddd t<\infty.
\end{align*}
Consequently, it follows
\[F:=-\nu L\eta-B(v+\eta)\in L^4(t_0/2,1;H).\]
Together with the standard smoothing estimate for the Stokes semigroup
\[\|e^{-\nu tL}v\|_{\infty}\lesssim_\nu t^{-1/2}\|v\|,\qquad \forall v\in H,\ t>0,\]
and the Duhamel formula, this implies 
\begin{align*}
    \|v(t)\|_{\infty}&\lesssim_\nu (t-t_0/2)^{-1/2}\|v(t_0/2)\|+\int_{t_0/2}^t(t-s)^{-1/2}\|F(s)\|\ddd s\\&\lesssim_{\nu,t_0}\|v(t_0/2)\|+\|F\|_{L^4(t_0/2,1;H)}<\infty,
\end{align*}
and thus \eqref{NS19-0}. 
\end{proof}

For any $\fw_1\in H$, we introduce $\fw(\cdot)$ as the solution of the following dual equation
\begin{align}\label{NS20}
-\partial_t\fw+\nu L\fw+\TT_{v+\eta}^*\fw=0,\qquad \fw(1)=\fw_1,
\end{align}
where $\TT^*_u$ is defined in \eqref{NS20-6}. We have the following wellposedness and regularity results for this equation.
\begin{lemma}\label{lemma_ns_dual_regularity}There exists a unique solution $\fw(\cdot)$ of the dual equation \eqref{NS20} such that for any $R>0$, $(u,\eta)\in B_{H\times E}(R)$, and $\fw_1\in H$, it follows
    \begin{align}
        \label{NS21-1}
        \|\fw\|^2_\XXX+\sup_{0\le t<1}\!\big((1-t)\|\nabla \fw(t)\|^2\big)+\int_0^1\!(1-t)\big(\|\partial_t\fw\|^2+\|L\fw\|^2\big)\ddd t\lesssim_{\nu,R}\|\fw_1\|^2,
    \end{align}
    where $\XXX$ is defined in \eqref{NS13-1}. Moreover, if $\eta\in E\cap C^l([0,1];H_N)$ for some integer $l\ge 0$, then 
    \begin{align}\label{NS20-1}
        \partial_t^k\fw(\cdot)\in\XX(t_0,t_1),
    \end{align}
    for any integer $0\le k\le l$ and $0<t_0<t_1<1$. Here, $\XX(t_0,t_1)$ is defined in \eqref{NS19-1}. In particular,
    \begin{align}\label{NS20-2}
        \fw(\cdot)\in H_{\mathrm{loc}}^{l+1}(0,1;H)
        \cap C^l((0,1);V).
    \end{align}
\end{lemma}
\begin{proof}\textbf{Step I.} Fix arbitrary $R>0$ and $(u,\eta)\in B_{H\times E}(R)$. Proceeding similarly as in the derivation of \eqref{NS15} yields
\begin{align}\label{NS21}
   - \frac{\ddd}{\ddd t}\|\fw(t)\|^2+\nu\|\nabla\fw\|^2\lesssim_\nu \|\nabla(v+\eta)\|^2\|\fw\|^2.
\end{align}
Together with the Gronwall inequality and \eqref{NS13-3}, this implies 
\begin{align}
    \label{NS22}\sup_{t\in[0,1]}\|\fw(t)\|^2+\int_0^1\|\nabla \fw(t)\|^2\ddd t\lesssim_{\nu,R}\|\fw_1\|^2
\end{align}
Furthermore, by testing \eqref{NS20} against $(1-t)L\fw$ and applying estimate \eqref{NS20-9}, one has
\begin{align*}
    -\frac{\ddd}{\ddd t}\big((1-t)\|\nabla \fw(t)\|^2\big)&+\nu(1-t)\|L \fw\|^2\\&\quad\le \|\nabla\fw\|^2+C_\nu\|v+\eta\|^2\|\nabla(v+\eta)\|^2\big((1-t)\|\nabla \fw(t)\|^2\big),
\end{align*}
which, combined with the Gronwall inequality, \eqref{NS13-3}, and \eqref{NS22}, implies 
\begin{align}
    \label{NS23}
    \sup_{0\le t<1}(1-t)\|\nabla \fw(t)\|^2+\nu\int_0^1(1-t)\|L\fw\|^2\ddd t\lesssim_{\nu,R}\|\fw_1\|^2.
\end{align}
To bound $\partial_t \fw$, notice that by utilizing the equation \eqref{NS20}, the Young inequality, and \eqref{NS20-9}, it follows
\[\|\partial_t\fw\|^2\lesssim_\nu \|L\fw\|^2+\|v+\eta\|^2\|\nabla(v+\eta)\|^2\|\nabla\fw\|^2.\]
Consequently, by applying\eqref{NS13-3} and \eqref{NS23}, one gets
\begin{align}
    \label{NS24}\int_0^1(1-t)\|\partial_t\fw\|^2\ddd t\lesssim_{\nu,R}\|\fw_1\|^2.
\end{align}
On the other hand, by using \eqref{NS16-3}, \eqref{NS13-3}, \eqref{NS19-3}, \eqref{NS22}, and \eqref{NS23}, one obtains
\begin{align*}
    \int_0^1\|\TT^*_{v+\eta}\fw\|_{V'}^2\ddd t &\lesssim \sup_{0\le t\le \frac{1}{2}} \|\nabla \fw(t)\|^2\int_0^{\frac{1}{2}}\|\nabla(v+\eta)\|^2\ddd t\\&\qquad+\sup_{\frac{1}{2}<t\le 1}\|\nabla (v+\eta)\|^2\int_{\frac{1}{2}}^1\|\nabla \fw\|^2\ddd t\lesssim_{\nu,R}\|\fw_1\|^2,
\end{align*}
Combining this with the equation \eqref{NS20} and \eqref{NS22} leads to
\begin{align*}
    \|\partial_t\fw\|_{L^2(0,1;V')}\lesssim_{\nu,R}\|\fw_1\|.
\end{align*}
Together with \eqref{NS22}--\eqref{NS24}, this gives \eqref{NS21-1} and the wellposedness of \eqref{NS20} via a standard compactness argument.

\noindent\textbf{Step I\!I.} Next, we turn to the higher regularity of $\fw$. As in the proof of Lemma \ref{lemma_ns_regularity}, it suffices to establish \eqref{NS20-1} via an induction argument. The case $k=0$ is ensured by \eqref{NS21-1}. Suppose that \eqref{NS20-1} holds for all $0\le k'<k$. Fix arbitrary $0<t_0<t_1<1$. Choose a non-negative $\chi\in C_c^\infty((0,1))$ such that $\chi\equiv 1$ on $[t_0,t_1]$. By induction hypothesis, one has 
\[\fw^{(k)}:=\chi\partial_t^k\fw\in L^2(0,1;H).\]
Through direct calculation, it follows
\begin{align*}-\partial_t\fw^{(k)}+\nu L\fw^{(k)}=-\TT^*_{v+\eta} \fw^{(k)}+g_k,\qquad \fw^{(k)}(1)=0,
\end{align*}
where 
\[g_k:=-\chi'\partial_t^k\fw-\chi\ssum_{j=1}^{k}\binom{k}{j}\TT^*_{\partial_t^j (v+\eta)} \partial_t^{k-j}\fw.\]
Notice that by \eqref{NS20-7}, \eqref{NS19-1}, and the induction hypothesis, one has
\[\|\chi\TT^*_{\partial_t^j (v+\eta)} \partial_t^{k-j}\fw\|_{L^2(0,1;H)}\lesssim\|\sqrt{\chi}L\partial_t^j (v+\eta)\|_{L^2(0,1;H)}\|\sqrt{\chi}\partial_t^{k-j}\fw\|_{C([0,1];V)}<\infty\]
for any $1\le j\le k$. Consequently, it follows
\[g_k\in L^2(0,1;H).\]
Moreover, an application of \eqref{NS20-8} and \eqref{NS20-5} gives
\[\TT^*_{v+\eta}\fw^{(k)}\in L^2(0,1;V').\]
Utilizing the above regularity results and repeating the bootstrap argument in the proof of Lemma \ref{lemma_ns_regularity}, one gets
\[\fw^{(k)} \in \XX(0,1).\]
Since $\partial_t^k\fw$ coincides with $\fw^{(k)}$ on $[t_0,t_1]$, one obtains $\partial_t^k\fw\in \XX(t_0,t_1)$. By induction, this completes the proof.
\end{proof}
Now we are in a position to verify the hypothesis \eqref{hyp:linearized}.
\begin{prop}\label{prop_ns_linearized}
Let $H_N$ be the linear space spanned by the localized modes $e_1,\ldots,e_{33}$ constructed in Proposition~\ref{prop_saturating_ns}. Then, for any $u\in H$ and $\ell$-almost every $\eta\in E$, it follows
\begin{align}
    \label{NS25}\overline{\ran D_\eta S(u,\eta)}^{H}=H.
\end{align}
Here, $\ell=\DDD(\eta^*)$.
\end{prop}
\begin{proof} Denote by $\Omega_0$ the set of full probability given in Propositions \ref{prop_B1} and \ref{noise_observability}. Fix arbitrary $u\in H$ and $\eta\in \eta^*(\Omega_0)$. Introduce $\fw$ as the solution of the dual equation \eqref{NS20} with terminal data given by $\fw(1)=\fw_1\in(\ran D_\eta S(u,\eta))^\perp$. We claim that
\begin{align}\label{NS26}
    \fw(t)\perp F_n,\qquad \forall t\in[0,1],\ n\ge0.
\end{align}

\noindent\textbf{Step I.} Let $w$ be the solution of the linearized equation \eqref{NS16} with the initial data and profile of the noise given by
\[u'=0,\qquad\eta'=\II h,\qquad h\in C_c^\infty((0,1);H_N).\]
Define $\fu(\cdot):=w(\cdot)+\eta'(\cdot)$. Then, it follows
\[\partial_t \fu+\nu L\fu+\TT_{v+\eta}\fu=h,\qquad \fu(0)=0,\qquad \fu(1)=D_\eta S(u,\eta)\eta'.\]
Since $\fu,\fw\in\XXX$ and $\fw_1\in (\ran D_\eta S(u,\eta))^\perp$, by integrating by parts and using \eqref{NS20}, one gets
\begin{align*}
    0&=\langle D_\eta S(u,\eta)\eta',\fw_1\rangle=\langle \fu(1),\fw_1\rangle
      \\&=\int_0^1\left(\langle\partial_t \fu,\fw\rangle+\langle \fu,\partial_t\fw\rangle\right)\ddd t=\int_0^1\langle h(t),\fw(t)\rangle\,\ddd t,
\end{align*} 
which ensures \eqref{NS26} for $F_0=H_N$.

\smallskip\noindent\textbf{Step I\!I.} By induction, suppose that \eqref{NS26} holds for some $n\ge0$. Fix arbitrary $\fe\in F_n$. Since $F_n\subset D(L)$ and $\langle \fe,\fw(t)\rangle=0$, by testing \eqref{NS20} against $\fe$ and applying \[\TT_{v+\eta}\fe=\TT_\fe(v+\eta),\]
one gets
\begin{align*}
    0=\frac{\ddd}{\ddd t}\langle \fw(t),\fe\rangle=\nu\langle L\fe,\fw\rangle+\langle \TT_{\fe}v,\fw\rangle+\langle \TT_{\fe}\eta,\fw\rangle,
\end{align*}
which, together with \eqref{B4-0}, implies 
\begin{align}
    \label{NS27}\fd+\ssum_{j=1}^N\fa_j\II^l\ZZ_j=0,
\end{align}
where
\[\fd:=\nu\langle L\fe,\fw\rangle+\langle\TT_\fe v,\fw\rangle,
    \qquad \fa_j:=b_j\langle\TT_{e_j}\fe,\fw\rangle .
\]
Notice that by \eqref{NS20-7}, \eqref{NS20-8}, \eqref{NS19-2}, and \eqref{NS20-2}, one has $\fd,\fa_j\in H^{l+1}_{\loc}(0,1)$ for each $j=1,\ldots, N$. Thus, by differentiating \eqref{NS27} $l$ times, it follows
\[\fb+\ssum_{j=1}^N\fa_j\ZZ_j=0,\]
where
\[\fb:=\partial_t^l \fd+\ssum_{j=1}^N\ssum_{i=1}^l\binom{l}{i}(\partial_t^i\fa_j)\,\II^i\ZZ_j.\]
Since $\II^i\ZZ_j\in C^1([0,1])$ for $i\ge1$, one has $\fa_1,\ldots,\fa_N,\fb\in H^1_{\loc}(0,1)$. This, together with $b_j\neq 0$ for $j=1,\ldots,N$ and an application of Proposition~\ref{noise_observability}, implies 
\begin{align}\label{NS27-1}
    \langle\TT_{e_j}\fe,\fw(t)\rangle=0,\qquad \forall 1\le j\le N,\ t\in[0,1].
\end{align}
Combining this with the definition \eqref{NS2-0} of $F_{n+1}$ yields
\[\fw(t)\perp F_{n+1},\qquad \forall t\in[0,1].\]
By induction, this gives \eqref{NS26} as claimed.

\smallskip\noindent\textbf{Step I\!I\!I.} To complete the proof, we exploit the unique continuation
property established by Fabre \cite{Fab96}. Fix arbitrary $0<t_0<t_1<1$. By the regularity results \eqref{NS19-0} and \eqref{NS20-1} combined with the basic property of the Leray projection, one may find $\bfp\in L^2(t_0,t_1;H^1)$ such that
\begin{align}
    \label{NS32-1}-\partial_t\fw-\nu\Delta\fw-\big(\nabla\fw+(\nabla\fw)^t\big)(v+\eta)+\nabla\bfp=0
\end{align}
holds in $L^2(t_0,t_1;L^2)$. On the other hand, for any $t\in [t_0,t_1]$, by applying Corollary \ref{coro_local_rigidity} combined with \eqref{NS20-2}, \eqref{NS26}, and \eqref{NS27-1}, it follows
\[\fw(t,x)=\frac{1}{|\GG|}\int_\GG\fw(t,x')\ddd x'=:c(t),\qquad \forall x\in \GG.\]
where, due to \eqref{NS20-1}, one has 
\[c(\cdot)\in H^1(t_0,t_1;\R^2).\]
Define
\[\tilde{\fw}(t,x):=\fw(t,x)-c(t),\qquad\tilde{\bfp}(t,x):=\bfp(t,x)-c'(t)\cdot x.\]
Then, $(\tilde{\fw},\tilde{\bfp})$ is a solution of \eqref{NS32-1} with the same coefficient $v+\eta$. Notice that 
\[\tilde{\fw}=0,\qquad\mbox{in $(t_0,t_1)\times \GG$},\]
and $v+\eta\in L^\infty((t_0,t_1)\times D)$. By applying Theorem~1.4 in \cite{Fab96}, one gets
\[\tilde{\fw}=0, \qquad\mbox{in $(t_0,t_1)\times D$},\]
which implies
\[\fw(t,x)=c(t),\qquad \mbox{in $(t_0,t_1)\times D$}.\]
Combining this with the no-slip boundary condition gives 
\[\fw (t)\equiv 0,\qquad \forall t\in [t_0,t_1].\]
Since $t_0,t_1$ are arbitrary and $\fw\in C([0,1];H)$, this yields $\fw_1\equiv0$ and thus \eqref{NS25} for every $\eta\in\eta^*(\Omega_0)$.
\end{proof}

\subsubsection{Stability and Lyapunov function}
Finally, we verify the hypothesis \eqref{hyp:stability} required in Theorem \ref{MT}.
\begin{prop}\label{prop_stability}
    There exists a constant $C_\nu>0$ such that for any $u,u'\in H$ and $\eta\in E$, it follows
    \begin{align}
        \label{NS28}
        d(S(u,\eta),S(u',\eta))\le \exp\left(C_\nu\int_0^1\|\nabla u(t;u,\eta)\|^2\ddd t\right) d(u,u'),
    \end{align}
    where $d(u,u'):=1\wedge \|u-u'\|$ and $u(t;u,\eta)$ denotes the solution of \eqref{NS1} at time $t$ with the initial data and profile of the noise given by $(u,\eta)$. Moreover, there are constants $\kappa,c_\nu>0$ and $\theta\in (0,1)$ such that
    \begin{align}
        \label{NS29}
        \E\exp\left(\kappa\|S(u,\eta^*)\|^2+c_\nu\int_0^1\|\nabla u(t;u,\eta^*)\|^2\ddd t\right)\lesssim e^{\theta\kappa\|u\|^2}.
    \end{align}
    In particular, the hypothesis \eqref{hyp:stability} holds.
\end{prop}
\begin{proof} The estimate \eqref{NS28} follows from the standard energy method; see Proposition 2.1.25 in \cite{KS12}. In fact, the same argument gives
\begin{align}\label{NS28-1}
\sup_{0\le t\le1}d(u(t;u,\eta),u(t;u',\eta))
&\le d(u,u')\exp\left(C_\nu\int_0^1\|\nabla u(t;u,\eta)\|^2\ddd t\right).
\end{align} 
The continuity of the map
\[(u,\eta)\mapsto \int_0^1\|\nabla u(t;u,\eta)\|^2\ddd t\]
is a direct consequence of \eqref{NS15-1}. Therefore, it remains to establish \eqref{NS29}. For simplicity, we write 
\[u(t):=u(t;u,\eta^*),\qquad v(t):=u(t)-\eta^*(t).\]
Let $\delta\in(0,1]$ to be determined later; see \eqref{NS31}. Define
\[u^\delta(t):=v(t)+\eta^\delta(t),\]
where for $l=0$, $\eta^\delta$ is the random variable indicated in Proposition \ref{prop_B6}, and for $l\ge 1$, $\eta^\delta:=\eta^*$. Notice that for any $l\ge 0$, $\eta^\delta$ is a random variable valued in $H^1(0,1;H_N)$. Therefore, $u^\delta$ satisfies the equation
\begin{align}
    \label{NS30}
    \partial_t u^\delta+\nu Lu^\delta+B(u)=\partial_t \eta^\delta-\nu L(\eta^*-\eta^\delta),\qquad u^\delta(0)=u,\qquad u^\delta(1)=u(1).
\end{align}
Since \eqref{B10} holds for $\eta^\delta$ with any $l\ge 0$, one has
\begin{align}
    \label{NS33}\|L (\eta^*-\eta^\delta)\|_{L^\infty(0,1;H)}+\|\nabla(\eta^*-\eta^\delta)\|_{L^\infty(0,1;L^\infty)}\lesssim_N\delta.
\end{align}
This, together with the standard energy method applied to \eqref{NS30} and the relation
\begin{align}
    \label{NS32}u-u^\delta=\eta^*-\eta^\delta,
\end{align}
gives
\begin{align*}
    \frac{1}{2}\frac{\ddd}{\ddd t}\|u^\delta(t)\|^2+\nu\|\nabla u^\delta(t)\|^2\le C_N\delta \|u^\delta\|^2+(\|\partial_t\eta^\delta\|+C_{N,\nu}\delta)\|u^\delta\|.
\end{align*}
By choosing $\delta\in (0,1)$ such that
\begin{align}
    \label{NS31}C_N\delta \le \frac{c_{\pp}\nu}{4},
\end{align}
where $c_{\pp}$ denotes the constant in the Poincar\'e inequality, one gets
\begin{align*}
    \frac{\ddd}{\ddd t}\|u^\delta(t)\|^2+\nu\|\nabla u^\delta(t)\|^2\lesssim_{N,\nu} \|\partial_t\eta^\delta\|^2+1.
\end{align*}
Therefore, it follows that
\begin{align*}
    \frac{\ddd}{\ddd t}\|u^\delta(t)\|^2+\frac{\nu c_\pp}{2}\| u^\delta(t)\|^2+\frac{\nu}{2}\|\nabla u^\delta(t)\|^2\lesssim_{N,\nu} \|\partial_t\eta^\delta\|^2+1,
\end{align*}
which, together with the Gronwall inequality and \eqref{NS30}--\eqref{NS32}, ensures the existence of a constant $\theta\in (0,1)$ such that
\begin{align*}
    \|u(1)\|^2+\frac{\nu\theta}{4}\int_0^1\|\nabla u(t) \|^2\ddd t\le \theta\|u\|^2+C_{N,\nu}\left(1+\int_0^1\|\partial_t \eta^\delta(t)\|^2\ddd t\right).
\end{align*}
Together with \eqref{B11} which holds for $\eta^\delta$ with any $l\ge 0$, this gives \eqref{NS29} with sufficiently small $\kappa$ and $c_\nu:=\frac{\kappa\nu\theta}{4}$.
\end{proof}

\subsection{Proof of Theorem \ref{theorem_ns}}
\noindent\textbf{Step I.} By applying Theorem~\ref{MT}, there is a unique invariant measure $\mu$ for the discrete process $\{u(n)\}_{n\ge0}$ satisfying $\langle e^{\kappa\|\cdot\|^2},\mu\rangle<\infty$, where the parameter $\kappa>0$ is chosen in Proposition~\ref{prop_stability}. Moreover, there is a positive constant $\kappa_1$ such that 
\begin{align}
    \label{NS36}
    \|\DDD(u(n))-\mu\|^*_{\lip(H)}\lesssim e^{-\kappa_1 n}(1+\|u_0\|^2),\qquad\forall n\ge 0.
\end{align}
This establishes the first statement.

\noindent \textbf{Step I\!I.} We turn to the second statement. The statistical 1-periodicity of $\{u(t;\mu)\}_{t\ge0}$ follows from the invariance of $\mu$ and independence of the noises $\{\eta_n\}_{n\ge 1}$. To prove \eqref{Intro8}, we adopt an idea from Remark~4.5 of \cite{KNS20}. Fix arbitrary initial data $u_0\in H$ and write
\[\mu_n:=\DDD(u(n;u_0)).\]
Define the Wasserstein distance associated with the metric $d(u,u'):=1\wedge \|u-u'\|$ by
\[W_d(\lambda,\lambda'):=\inf\E d(X,X'),\]
where the infimum is taken over all couplings $(X,X')$ of $(\lambda,\lambda')$. According to the Kantorovich--Rubinstein theorem, see Theorem 1.2.32 in \cite{KS12}, there is an optimal coupling $(X_n,Y_n)$ such that
\begin{align}
    \label{NS38}W_d(\mu_n,\mu)=\E d(X_n,Y_n).
\end{align}
For $s\in[0,1)$, we denote
\[X_{n,s}=u(s;X_n,\eta),\qquad Y_{n,s}=u(s;Y_n,\eta),\]
where the noise $\eta$ is independent of $X_n,Y_n$. By the invariance of $\mu$ and independence of the noises $\{\eta_n\}_{n\ge 1}$, one has
\[\DDD(X_{n,s})=\DDD(u(t;u_0)),\qquad \DDD(Y_{n,s})=\DDD(u(t;\mu))\]
with $n:=[t]$ and $s:=t-[t]$. Together with \eqref{NS28-1}, the fact $d\le 1$, and the H\"older inequality, for any $\epsilon\in (0,1)$, this implies 
\begin{align}\label{NS37}
    \notag\|\DDD(u(t;u_0))-&\DDD(u(t;\mu))\|_{\lip(H)}^*\le 2 \E d(X_{n,s},Y_{n,s})\le 2 \E d(X_{n,s},Y_{n,s})^\epsilon\\&\le 2\E\left( d(X_n,Y_n)^\epsilon\exp\left( C_\nu\epsilon\int_0^1\|\nabla u(s;Y_n,\eta)\|^2\ddd s\right)\right) \notag\\&\le 2\left(\E d(X_n,Y_n)\right)^\epsilon\left( \E\exp\left(\frac{C_\nu\epsilon}{1-\epsilon} \int_0^1\|\nabla u(s;Y_n,\eta)\|^2\ddd s\right)\right)^{1-\epsilon}.
\end{align}
Choose $\epsilon$ sufficiently small so that $\frac{C_\nu\epsilon}{1-\epsilon}\le c_\nu$, where $c_\nu$ is the constant entering \eqref{NS29}. Then, one has
\begin{align*}
    \left(\E\exp\left(\frac{C_\nu\epsilon}{1-\epsilon} \int_0^1\|\nabla u(s;Y_n,\eta)\|^2\ddd s\right)\right)^{1-\epsilon}\lesssim \left( \int_H e^{\kappa\|u\|^2}\mu(\ddd u)\right)^{1-\epsilon}<\infty.
\end{align*}
This, together with \eqref{NS38} and \eqref{NS37}, implies 
\begin{align*}
    \|\DDD(u(t;u_0))-\DDD(u(t;\mu))\|_{\lip(H)}^* \lesssim W_d(\mu_n,\mu)^\epsilon.
\end{align*}
Combining this with \eqref{NS36} and the estimate  
\begin{align}
    \label{NS35}W_d(\lambda,\lambda')\le 2\|\lambda-\lambda'\|^*_{\lip(H)},\qquad \forall \lambda,\lambda'\in \PPPP(H),
\end{align}
whose proof is postponed to the last step, one obtains \eqref{Intro8} and thus the second statement.

\noindent\textbf{Step I\!I\!I.} We turn to the third statement. Notice that in the case of white-in-time noise, the solutions of \eqref{Intro1} form a family $(u_t,\PP_u)$ of time-homogeneous Markov processes. Define the transition operators associated with this Markov family by 
\begin{align*}
	\PPPPP_tf(u):=\int_{H}f(v)P_t(u,\ddd v),\qquad\PPPPP^{*}_t\lambda(\Gamma):=\int_{H}P_t(u,\Gamma)\lambda(\ddd  u),  
\end{align*}
where 
\begin{align*}P_t(u,\Gamma):=\PP_u\left\{u_t\in\Gamma\right\}
\end{align*}
is the transition function. For any $s\ge0$, it follows
\[\PPPPP^{*}_1\PPPPP^{*}_s\mu=\PPPPP^{*}_s\PPPPP^{*}_1\mu=\PPPPP_s^*\mu.\]
By uniqueness of the invariant measure for the discrete process $\{u(n)\}_{n\ge 0}$,
\[\PPPPP_s^*\mu=\mu,\qquad\forall s\ge 0,\]
which implies that $\mu$ is the unique invariant measure of $\{u(t)\}_{t\ge0}$. Together with \eqref{Intro8}, this gives the exponential convergence estimate \eqref{Intro9}. 

\noindent\textbf{Step I\!V.} Finally, we prove \eqref{NS35}. By the Kantorovich--Rubinstein theorem, it follows
\[W_d(\lambda,\lambda')=\sup_{\lip_d(f)\le 1}|\langle f,\lambda\rangle-\langle f,\lambda'\rangle|,\]
where 
\[\lip_d(f):=\sup_{u\neq u'}\frac{|f(u)-f(u')|}{d(u,u')}.\]
Notice that if $\lip_d(f)\le 1$, then 
\[\|f-f(0)\|_{\infty}\le 1,\qquad \sup_{u\neq u'}\frac{|f(u)-f(u')|}{\|u-u'\|}\le 1,\]
which implies 
\[\|f-f(0)\|_{\lip(H)}\le 2.\]
Consequently, one has
\begin{align*}
    W_d(\lambda,\lambda')=\sup_{\lip_d(f)\le 1}|\langle f-f(0),\lambda\rangle-\langle f-f(0),\lambda'\rangle|\le 2\|\lambda-\lambda'\|^*_{\lip(H)}
\end{align*}
as claimed in \eqref{NS35}.
\appendix
\section{Proof of Proposition \ref{prop_coupling_criterion}}\label{proof_of_criterion}
In \cite{KS12}, the authors proposed a similar abstract criterion Theorem 3.1.7 based on the recurrence and exponential squeezing properties, where they require that $g$ is a non-decreasing function of $\|x\|$ and the moment estimate \eqref{PMT0} holds for any initial data $x\in H$. We shall show that under the current weaker conditions, the existence of a unique invariant measure and the mixing estimate \eqref{PMT3-1} still hold. The proof follows from that of Theorem 3.1.7 in \cite{KS12} with necessary modifications.

First, repeating Steps 1--4 therein, there is a random time $\bm l$ and positive constants $\alpha_1,\alpha_2$ such that for any $\bfx\in \bfH$, 
\begin{align}
    \label{A1}\|X_n-X_n'\|\lesssim e^{-\alpha_1(n-\bm l)},\qquad \forall n\ge \bm l
\end{align}
$\PP_{\bfx}$-almost surely, and 
\begin{align}
    \label{A2}\E_{\bfx} e^{\alpha_2\bm l}\lesssim g(x)+g(x').
\end{align}
Indeed, the above estimates do not rely on the radial dependence of $g$ and  thus hold without any modifications.

Second, repeating the derivation of (3.40) in \cite{KS12} and using \eqref{A1}, \eqref{A2}, one has 
\begin{align}
    \label{A3}\|P_n(x,\cdot)-P_n(x',\cdot)\|^*_{\lip(H)}\lesssim \big(g(x)+g(x')\big)e^{-\kappa n},\qquad\forall n\ge 0, x,x'\in H,
\end{align}
where $P_n(x,\cdot):=\PP_x\{X_n\in\cdot\}$ denotes the transition kernel. Again the derivation does not require the radial dependence of $g$. 

Finally, by the Kolmogorov--Chapman relation combined with \eqref{A3} and \eqref{PMT0}, for any integer $m,n\ge0$ and $f\in \lip(H)$ satisfying $\|f\|_{\lip(H)}\le 1$, one has 
\begin{align*}
    |\langle f,P_n(x,\cdot)\rangle-&\langle f,P_{m+n}(x_*,\cdot)\rangle|\\&\le \int_H\left|\int_H f(x') P_n(x,\ddd x')-\int_H f(x') P_n(\hat x,\ddd x')\right|P_m(x_*,\ddd \hat x)\\&\lesssim e^{-\kappa n}\int_H \big( g(x)+g(\hat x)\big)P_m(x_*,\ddd\hat x)\lesssim e^{-\kappa n}g(x),
\end{align*}
which implies 
\[\sup_{m\ge 0}\|P_n(x,\cdot)-P_{m+n}(x_*,\cdot)\|^*_{\lip(H)}\lesssim e^{-\kappa n}g(x).\]
This ensures the existence of a unique invariant measure and the mixing estimate \eqref{PMT3-1}.

\section{Auxiliary properties of the noise}\label{app_noise}

We collect the properties of the noise $\zeta$ defined in \eqref{Intro3}, which play an important role in Section~\ref{applicationI}.

\subsection{Decomposition and convergence}
Let $H$ be a separable Hilbert space endowed with the norm $\|\cdot\|$. Define a random process
\begin{align}\label{B0}
    \eta^*(t):=\ssum_{j=1}^N \ssum_{k=1}^\infty b_j\xi_{kj} e_j(\II^{l+1}h_k)(t),
\end{align}
where $\{b_j\}_{j=1}^N$ are non-zero real numbers, $l $ is a non-negative integer, $\{e_j\}_{j=1}^N\subset H$, and 
\[h_k(t):=\sqrt{2}\cos\left(\left(k-\frac{1}{2}\right)\pi t\right),\qquad \II h(t):=\int_0^t h(s)\ddd s.\]
The family $\{\xi_{kj}\}_{k,j}$ consists of independent random variables such that the random sequences $\{\xi_{k1}\}_{k\ge 1},\ldots,\{\xi_{kN}\}_{k\ge 1}$ are identically distributed and satisfy \eqref{Intro5} and \eqref{Intro6}. Denote 
\[\fe_{kj}(t):=b_je_j(\II^{l+1}h_k)(t),\]
so one has 
\begin{align}
    \label{B1}\eta^*=\ssum_{j=1}^N\ssum_{k=1}^\infty \xi_{kj}\fe_{kj}.
\end{align}
For $\alpha\in(0,1)$ and a Banach space $\XXX$, we define the little H\"older space
\[c^\alpha([0,1];\XXX):=\overline{C^\infty([0,1];\XXX)}^{C^\alpha([0,1];\XXX)}\]
endowed with the usual H\"older norm. Let $c_0^\alpha([0,1];\XXX)$ denote the space of paths in $c^\alpha([0,1];\XXX)$ that vanish at $t=0$.
\begin{prop}\label{prop_B1} The following statements hold for $\eta^*$.
    \begin{enumerate}
    \item For any $\alpha\in(0,\frac12)$ and non-negative integer $l$, the series in \eqref{B1} converges almost surely in $c_0^\alpha([0,1];H_N)$ and $C^l([0,1];H_N)$, where $H_N:=\Span\{e_{1},\ldots,e_N\}$.
    \item For any $\alpha\in(0,\frac12)$, it follows that
    \[\overline{\Span\{\fe_{kj}| k\ge 1,\ 1\le j\le N\}}^{C^\alpha([0,1];H_N)}=c_0^\alpha\big([0,1];H_N\big).\]
    \item For any $\alpha\in(0,\frac12)$, there exists a positive constant $c_\alpha$ such that
    \begin{align}
        \label{B2}
        \E\exp\left(c_\alpha\|\eta^*\|^2_{C^\alpha([0,1];H)}\right)+\E\exp\left(c_\alpha\|\eta^*\|^2_{C^l([0,1];H)}\right)<\infty.
    \end{align}
    
    \item For any $\delta>0$ and  any $\alpha\in(0,\frac12)$, 
    \[\PP\{\|\eta^*\|_{C^{\alpha}([0,1];H)}<\delta\}>0.\]
    \end{enumerate}
\end{prop}
\begin{proof}\textbf{Step I.} Due to the boundedness of the operator $\II^l$, to prove the convergence, it suffices to consider the case $l=0$. Define the partial sum
\begin{align}
    \label{B2-1}\eta^*_n:=\ssum_{j=1}^N \ssum_{k=1}^n b_j\xi_{kj} e_j(\II^{l+1}h_k)(t),\qquad \eta^*_0=0.
\end{align}
We claim that 
\begin{align}
    \label{B3}
    \|\eta^*_n-\eta^*_m\|_{L^p(\Omega;C^{\theta-2/p}([0,1];H))}\lesssim \sqrt{p}(n+1)^{\theta-1/2}
\end{align}
for any integer $m>n\ge 0$ and $p\ge 6$, $\theta\in [\frac{3}{p},\frac{1}{2})$. To see this, we need the following Khintchine-type inequality, whose proof can be found in Theorem 2.7.5 in \cite{Ver26}.  
\begin{lemma}
    Let $\{\xi_k\}_{k\ge 1}$ be a sequence of independent real-valued random variables such that
    \[\sup_{k\ge 1}\E\exp(c_0|\xi_k|^2)<\infty,\qquad\E\xi_k=0,\qquad\forall k\ge 1\]
    for some constant $c_0>0$. Then, for any $m\ge 1$, $a_1,\ldots,a_m\in \R$ and $p\ge 2$, it follows
    \[\left\|\ssum_{k=1}^m a_k\xi_k\right\|_{L^p(\Omega)}\lesssim\sqrt{p}\left(\ssum_{k=1}^m a_k^2\right)^{\frac{1}{2}}.\]
\end{lemma}
By applying the above lemma, for any $0\le s<t\le 1$, one has 
\begin{align*}
    &\left\|(\eta^*_m-\eta^*_n)(t)-(\eta^*_m-\eta^*_n)(s)\right\|_{L^p(\Omega;H)}\\&\qquad\qquad\qquad\qquad\qquad\le \ssum_{j=1}^N|b_j|\|e_j\|\left\| \ssum_{k=n+1}^m \xi_{kj}\int_s^t h_k(r)\ddd r\right\|_{L^p(\Omega)}\\&\qquad\qquad\qquad\qquad\qquad\lesssim \sqrt{p}\left(\ssum_{k=n+1}^m\left|\int_s^t h_k(r)\ddd r\right|^2\right)^{\frac{1}{2}},
\end{align*}
where for any $\theta\in[0,\frac12]$, by applying the Parseval identity to the orthonormal basis $\{h_k\}_{k\ge 1}$ of $L^2(0,1)$ and the trivial bound
\[\|\II h_k\|_\infty\lesssim k^{-1},\]
it follows
\begin{align*}
    \left(\ssum_{k=n+1}^m\left|\int_s^t h_k(r)\ddd r\right|^2\right)^{\frac{1}{2}}&\le  \left(\ssum_{k\ge 1}\left|\int_s^t h_k(r)\ddd r\right|^2\right)^{\theta} \left(4\ssum_{k=n+1}^\infty\|\II h_k\|_\infty^2 \right)^{\frac{1}{2}-\theta}\\&\lesssim (t-s)^\theta(n+1)^{\theta-\frac12}.
\end{align*}
Consequently, for any $\theta\in [0,\frac12]$, one has 
\begin{align}
    \label{B4}
    \left\|(\eta^*_m-\eta^*_n)(t)-(\eta^*_m-\eta^*_n)(s)\right\|_{L^p(\Omega;H)}\lesssim\sqrt{p} (t-s)^\theta(n+1)^{\theta-\frac12}.
\end{align}
To obtain bounds on the H\"older norms, we need the following Garsia–Rodemich–Rumsey inequality, which follows from Lemma 1.1 in \cite{GRR70} with the two auxiliary functions given by $u\mapsto |u|^p$ and $u\mapsto |u|^\theta$, respectively.
\begin{lemma}
    Let $p\ge 6$ and $\theta\in [\frac{3}{p},\frac{1}{2}]$. Then, for any $f\in C([0,1];H)$ satisfying $f(0)=0$, it follows 
    \[\|f\|_{C^{\theta-2/p}([0,1];H)}\lesssim\left(\int_0^1\int_0^1\frac{\|f(t)-f(s)\|^p}{|t-s|^{p\theta}}\ddd s\ddd t\right)^{\frac1p},\]
    provided that the right-hand side is finite.
\end{lemma}
Combining the above lemma with \eqref{B4} yields the claimed result \eqref{B3}. Now notice that $\{\eta^*_n\}_{n\ge 0}$ is a Cauchy sequence in $L^p(\Omega;C^{\theta-2/p}([0,1];H))$. As a direct consequence, for any $\alpha\in (0,\frac12)$, the sequence $\{\eta^*_n\}_{n\ge 0}$ converges in probability and in $C^\alpha([0,1];H)$. Since $c^\alpha_0([0,1];H_N)$ is separable, by applying the It\^o--Nisio lemma, see Theorem 3.1 in \cite{IN68}, the sequence $\{\eta^*_n\}_{n\ge 0}$ converges almost surely.

\noindent\textbf{Step I\!I.} We turn to the second statement. Since $H_N$ is a finite-dimensional space, it suffices to show 
\[\overline{\Span\{\II^{l+1}h_k|k\ge 1\}}^{C^\alpha([0,1];\R)}=c^\alpha_0([0,1];\R),\qquad\forall l\ge 0.\]
Indeed, due to the definition of $h_k$, one has
\[\overline{\Span\{\II^{l}h_k|k\ge 1\}}^{L^2(0,1)}=L^2(0,1).\]
Notice that the operator $\II: L^2(0,1)\to c_0^\alpha([0,1];\R)$ is continuous and has dense image. Consequently, one has
\[\overline{\Span\{\II^{l+1}h_k|k\ge 1\}}^{C^\alpha([0,1];\R)}=\overline{\II(L^2(0,1))}^{C^\alpha([0,1];\R)}=c_0^\alpha([0,1];\R),\]
which gives the second statement.

\noindent\textbf{Step I\!I\!I.} Next, we establish the third statement. Due to the boundedness of $\II^l$ again, it suffices to consider the case $l=0$. Fix arbitrary $\alpha\in (0,\frac12)$. By setting $n=0$ and sending $m\to\infty$ in \eqref{B3} combined with an application of the Fatou lemma, it follows that
\[\|\eta^*\|_{L^p(\Omega;C^\alpha([0,1];H))}\le C_\alpha\sqrt{p}.\]
Together with the Taylor expansion, the estimate
\[n!\ge \left(\frac{n}{e}\right)^n,\]
and choosing $c_\alpha=\frac{1}{4eC_\alpha^2}$, this implies that 
\begin{align*}
    \E\exp\big(c_\alpha\|\eta^*\|^2_{C^\alpha([0,1];H)}\big)&=\ssum_{n=0}^\infty\frac{c_\alpha^n}{n!}\E\|\eta^*\|^{2n}_{C^\alpha([0,1];H)}\\&\le \ssum_{n=0}^\infty\frac{c_\alpha^n}{n!}(C_\alpha\sqrt{2n})^{2n}\le \ssum_{n=0}^\infty(2ec_\alpha C_\alpha^2)^n=2,
\end{align*}
and thus the third statement.

\noindent\textbf{Step I\!V.} It remains to prove the last statement. Fix arbitrary $\delta>0$. By the almost sure convergence of $\{\eta^*_n\}_{n\ge 1}$, one can choose $n$ sufficiently large so that
\[\PP\{\|\eta^*-\eta^*_n\|_{C^\alpha([0,1];H)}<\delta/2\}>0.\]
Moreover, by the definition of $\eta^*$, there is a sufficiently small $\epsilon>0$ such that
\[\mcap_{j=1}^N\mcap_{k=1}^n\{|\xi_{kj}|<\epsilon\}\cap\{\|\eta^*-\eta^*_n\|_{C^\alpha([0,1];H)}<\delta/2\}\subset\{\|\eta^*\|_{C^{\alpha}([0,1];H)}<\delta\}.\]
Combining this with the independence of $\{\xi_{kj}\}_{k,j}$ and \eqref{Intro6} verifies the last statement.
\end{proof}

\subsection{Observability}
Next, we show that $\eta^*$ satisfies a Sobolev version of the Lipschitz-observability property introduced in \cite{KNS20}. To this end, we define 
\[\ZZ_t:=\ssum_{k\ge 1}\Xi_k (\II h_k)(t),\qquad \Xi_k:=(\xi_{k1},\ldots,\xi_{kN}),\]
so one has 
\begin{align}
    \label{B4-0}
    \eta^*=\ssum_{j=1}^N b_je_j \II^l\ZZ_j.
\end{align}
The following property plays an important role in the verification of the hypothesis \eqref{hyp:linearized}.
\begin{prop}\label{noise_observability}
    There is a set $\Omega_0$ of full probability such that the following statement holds. For any $\omega\in\Omega_0$ and functions $\fa_1,\ldots,\fa_N,\fb\in W_{\loc}^{1,1}(0,1)$, if
    \begin{align}
        \label{B4-1}\fb+\ssum_{j=1}^N\fa_j\ZZ_j=0,\qquad \mbox{on $(0,1),$}
    \end{align}
    then
    \begin{align}\label{B4-2}
        \fa_1=\ldots=\fa_N=\fb=0,\qquad \mbox{on $(0,1)$.}
    \end{align}
    Here, $\ZZ_j$ denotes the $j$-th component of $\ZZ$.
\end{prop}
To prove the above proposition, we need the following lemma, whose proof is postponed to the end of this section.
\begin{lemma}\label{noise_clt}
    Let $\{\Xi_k\}_{k\ge 1}$ be a sequence of independent $\R^N$-valued random vectors satisfying 
    \begin{align}
        \label{B5}\sup_{k\ge 1}\E|\Xi_k|^{2+\delta}<\infty,\qquad\E\Xi_k=0,\qquad  cI_N\le \cov(\Xi_k)\le CI_N,\qquad\forall k\ge 1
    \end{align}
    for some constants $\delta>0$ and $0<c\le C<\infty$. Suppose that $d_n:=\{d_{nk}\}_{k\ge 1}\in \ell^2$ is deterministic and satisfies
    \begin{align*}
        \|d_n\|_{\ell^2}=1,\qquad\lim_{n\to\infty}\|d_n\|_{\ell^\infty}=0.
    \end{align*}
    Then, there is a set $\Omega_0$ of full probability such that for any $\omega\in\Omega_0$ and $z\in \R^N$, one can find a subsequence $\{d_{n_j}\}_{j\ge 1}$ satisfying 
    \begin{align}
        \label{B6}\lim_{j\to\infty}\ssum_{k\ge 1}d_{n_jk}\Xi_k=z.
    \end{align}
\end{lemma}
\begin{proof}[Proof of Proposition \ref{noise_observability}]\textbf{Step I.} Since the random vector $\Xi_k$  has independent and identically distributed components, it follows
\begin{align}
    \label{B6-1}\cov \Xi_k= I_N\E|\xi_{k1}|^2.\end{align}
Moreover, from \eqref{Intro6}, for $C_*:=\sup_{k\ge 1}\|\rho_k\|_\infty$, one has 
\[\PP\left\{|\xi_{k1}|\le \frac{1}{4C_*}\right\}=\int_{\{|s|\le (4C_*)^{-1}\}}\rho_k(s)\ddd s\le \frac{1}{2},\]
which implies 
\[\E|\xi_{k1}|^2\ge \frac{1}{16 C^2_*}\PP\left\{|\xi_{k1}|\ge \frac{1}{4C_*}\right\}\ge\frac{1}{32C_*^2}>0.\]
This, together with \eqref{Intro5} and \eqref{B6-1}, verifies the condition \eqref{B5} for $\{\Xi_k\}_{k\ge 1}$. Fix arbitrary $t\in(0,1)$ and define
\[d_{nk}(t):=\sqrt{2^n}\int_t^{t+2^{-n}}h_k(s)\ddd s,\]
where $h_k$ is defined in \eqref{Intro4-1} and $n$ is sufficiently large so that $t+2^{-n}<1$. Since $\{h_k\}_{k\ge 1}$ is an orthonormal basis of $L^2(0,1)$ satisfying $\|h_k\|_\infty=\sqrt{2}$ for all $k\ge 1$, by the Parseval identity, one has
\[\|\{d_{nk}\}_{k\ge 1}\|_{\ell^2}=1,\qquad\|\{d_{nk}\}_{k\ge 1}\|_{\ell^\infty}\lesssim \frac{1}{\sqrt{2^n}}.\]
Then, an application of Lemma \ref{noise_clt} combined with the Fubini theorem ensures the existence of a set $\Omega_0$ with full probability such that for any $\omega\in\Omega_0$, almost every $t\in(0,1)$, and any $z\in \R^N$, there exists a subsequence $n_j$ satisfying \eqref{B6}.

\noindent\textbf{Step I\!I.} Now fix arbitrary $\omega\in\Omega_0$ and $\fa_1,\ldots,\fa_N,\fb\in W^{1,1}_{\loc}(0,1)$ such that \eqref{B4-1} holds. For any $t\in (0,1)$ and sufficiently large $n$, it follows
\[\frac{\fa(t+2^{-n})-\fa(t)}{\sqrt{2^{-n}}}\cdot \ZZ(t+2^{-n})+\frac{\ZZ(t+2^{-n})-\ZZ(t)}{\sqrt{2^{-n}}}\cdot \fa(t)+\frac{\fb(t+2^{-n})-\fb(t)}{\sqrt{2^{-n}}}=0.\]
Notice that each function in $W^{1,1}_{\loc}$ is differentiable almost everywhere and
\[\frac{\ZZ(t+2^{-n})-\ZZ(t)}{\sqrt{2^{-n}}}=\ssum_{k\ge 1}\Xi_k d_{nk}(t).\]
Therefore, for almost every $t\in (0,1)$, by applying \eqref{B6} with $z$ replaced by $\fa(t)$, one obtains
\begin{align*}
|\fa(t)|^2=0.
\end{align*}
Combining this with \eqref{B4-1} gives \eqref{B4-2} and thus completes the proof.
\end{proof}
We turn to the proof of Lemma \ref{noise_clt}.
\begin{proof}[Proof of Lemma \ref{noise_clt}] \textbf{Step I.} For simplicity, we write
\[Y_n:=\ssum_{k\ge 1}d_{nk}\Xi_k,\qquad Y_{n}^{(m)}:=\ssum_{k\ge m+1}d_{nk}\Xi_k.\]
Due to the independence of $\{\Xi_k\}_{k\ge 1}$, it follows that
\begin{align*}
    \E|Y_n^{(m)}|^2=\ssum_{k\ge m+1}|d_{nk}|^2\E|\Xi_k|^2\le \left(\sup_{k\ge 1}\E|\Xi_k|^{2+\delta}\right)^{\frac{2}{2+\delta}}\ssum_{k\ge m+1}|d_{nk}|^2\to0,
\end{align*}
as $m\to\infty$. By the It\^o--Nisio lemma, this implies that the series defining $Y_n$ converges almost surely. Restricting the probability space to an event of full probability, we may assume without loss of generality that this series converges for every $n\ge1$ and every $\omega\in\Omega$.

We claim that there exists a subsequence $n_j$ such that $Y_{n_j}$ converges weakly to some Gaussian random vector $Y\sim N(0,\Sigma)$ with the covariance matrix satisfying
\begin{align}
    \label{B7} cI_N\le \Sigma\le CI_N.
\end{align}
Indeed, by applying \eqref{B5}, one has
\[cI_N\le \cov (Y_n)=\ssum_{k\ge 1}|d_{nk}|^2 \cov(\Xi_k)\le CI_N,\]
which implies the existence of a subsequence $n_j$ such that 
\begin{align}
    \label{B8}\lim_{j\to\infty}\cov(Y_{n_j})= \Sigma
\end{align}
with $\Sigma$ satisfying \eqref{B7}. Moreover, for any $\epsilon>0$, it follows
\begin{align*}
    \ssum_{k\ge 1}\E\big(|d_{nk}\Xi_k|^2\I_{\{|d_{nk}\Xi_k|>\epsilon\}}\big)&\le \epsilon^{-\delta}\ssum_{k\ge 1}|d_{nk}|^{2+\delta}\E|\Xi_k|^{2+\delta}\\&\le\epsilon^{-\delta}\|d_n\|_{\ell^\infty}^\delta\left(\sup_{k\ge 1}\E|\Xi_k|^{2+\delta}\right)\to 0,
\end{align*}
as $n\to\infty$. Combining this, \eqref{B8}, and a generalized Lindeberg--Feller central limit theorem, see Proposition 6.2 in \cite{FK20}, one gets
\[Y_{n_j}\rightharpoonup Y\sim N(0,\Sigma).\]

\noindent\textbf{Step I\!I.} For any $z\in\R^N$ and integer $q\ge 1$, we define 
\[\A_{z,q}:=\left\{\liminf_{n\to\infty}|Y_n-z|\le \frac{1}{q}\right\}.\]
Notice that the covariance matrix $\Sigma$ is strictly positive, then one has $\supp Y=\R^N$. This, together with the Fatou lemma and the Portmanteau theorem, implies  
\begin{align}\label{B9}
    \PP(\A_{z,q})\notag&\ge \PP\left(\limsup_{j\to\infty}\left\{|Y_{n_j}-z|<\frac1q\right\}\right)\ge \limsup_{j\to\infty}\PP\left(\left\{|Y_{n_j}-z|<\frac1q\right\}\right)\\&\ge  \PP\left\{Y\in B_{\R^N}\left(z,\frac{1}{q}\right)\right\}>0.
\end{align}
On the other hand, for each integer $m\ge 1$, one has 
\[|Y_n-Y_n^{(m)}|\le \|d_{n}\|_{\ell^\infty}\ssum_{k=1}^m|\Xi_k|\to 0,\]
as $n\to\infty$, which gives 
\[\liminf_{n\to\infty}|Y_n-z|=\liminf_{n\to\infty}|Y_n^{(m)}-z|\]
and thus
\[\A_{z,q}=\mcap_{m\ge 0}\left\{\liminf_{n\to\infty}|Y_n^{(m)}-z|\le\frac{1}{q}\right\}\in\mcap_{m\ge1}\sigma\big(\Xi_k| k\ge m\big).\]
By the Kolmogorov zero-one law and \eqref{B9}, it follows that
\[\PP(\A_{z,q})=1.\]
Consequently, one has
\[\PP(\Omega_0)=1,\qquad \Omega_0:=\mcap_{q\ge 1}\left\{\liminf_{n\to\infty}|Y_n-z|\le \frac{1}{q},\ \forall z\in\QQ^N\right\}.\]
Since $\QQ^N$ is dense in $\R^N$, this completes the proof.
\end{proof}
\subsection{Approximation property for \texorpdfstring{$l=0$}{l=0}}
In this subsection, we approximate $\eta^*$ with $l=0$ by a family of random variables valued in $H^1(0,1;H_N)$. This property shall be used in the verification of the hypothesis $\eqref{hyp:stability}$.
\begin{prop}\label{prop_B6}
    Suppose that $l=0$. Then, for any $\delta>0$, there exists a random variable $\eta^\delta$ valued in $H^1(0,1;H_N)$ and a positive constant $c_\delta$ satisfying
    \begin{align}
        \label{B10}\eta^\delta(0)=0,\qquad\eta^\delta(1)=\eta^*(1),\qquad\|\eta^*-\eta^\delta\|_{C([0,1];H)}\le\delta
    \end{align}
    almost surely and
    \begin{align}
        \label{B11}
        \E\exp\left(c_\delta\int_0^1\|\partial_t\eta^\delta(t)\|^2\ddd t\right)<\infty.
    \end{align}
\end{prop}
\begin{proof}\textbf{Step I.} We first establish two auxiliary tail probability estimates. Let $\eta^*_n$ be the partial sum defined in \eqref{B2-1}. By taking $\theta=\frac3p$ and sending $m\to\infty$ in \eqref{B3} combined with an application of the Fatou lemma, it follows that
\begin{align}
    \label{B12}\|\eta^*_n-\eta^*\|_{L^p(\Omega;C([0,1];H))}\le C (n+1)^{\frac3p}\sqrt{\frac{p}{n+1}},\qquad\forall p> 6,\ n\ge0.
\end{align}
Fix arbitrary $\delta>0$ and choose $\epsilon>0$ sufficiently small and $n\ge 0$ sufficiently large so that
\[\frac{2C\sqrt{\epsilon}}{\delta}\le \frac12,\qquad \epsilon(n+1)>6.\]
Then, by setting $p=\epsilon(n+1)$ in \eqref{B12} and applying the Chebyshev inequality, for sufficiently large $n$, one has 
\begin{align*}
    \PP\{\|\eta^*_n-\eta^*\|_{C([0,1];H)}>\delta/2\}\le (n+1)^3\left(\frac{2 C}{\delta}\sqrt{\frac{p}{n+1}}\right)^{p}\le (n+1)^32^{-\epsilon(n+1)}.
\end{align*}
Consequently, there are positive constants $C_\delta,\kappa_\delta>0$ such that
\begin{align}
    \label{B13}\PP\{\|\eta^*_n-\eta^*\|_{C([0,1];H)}>\delta/2\}\le C_\delta e^{-\kappa_\delta n},\qquad\forall n\ge 0.
\end{align}
On the other hand, since $\{h_k\}_{k\ge 1}$ is an orthonormal basis of $L^2(0,1)$, by the Parseval identity, one has
\begin{align*}
    \int_0^1\|\partial_t\eta^*_n(t)\|^2\ddd t=\ssum_{k=1}^n\left\|\ssum_{j=1}^Nb_j\xi_{kj}e_j\right\|^2\le C_1\ssum_{k=1}^n\ssum_{j=1}^N|\xi_{kj}|^2,
\end{align*}
where $C_1$ depends on all $b_j,e_j$. Consequently, by the independence of $\{\xi_{kj}\}_{k,j}$, this implies 
\begin{align}
    \label{B14}
    \E\exp\left(c_0C_1^{-1} \int_0^1\|\partial_t\eta^*_n(t)\|^2\ddd t\right)\le \Pi_{k=1}^n\Pi_{j=1}^N\E\exp\big(c_0|\xi_{kj}|^2\big)\le M^{nN},
\end{align}
where $c_0$ is the constant given in \eqref{Intro5} such that
\[M:=\sup_{k\ge 1}\sup_{1\le j\le N}\E\exp\big(c_0|\xi_{kj}|^2\big)<\infty.\]
By applying the Chebyshev inequality combined with \eqref{B14} and choosing
\[\CC_0:=2c_0^{-1}C_1 N\log M,\]
one has
\begin{align}
    \label{B15}
    \PP\left\{ \int_0^1\|\partial_t\eta^*_n(t)\|^2\ddd t> \CC_0 n\right\}\le e^{-c_0C_1^{-1} \CC_0 n} M^{nN}= e^{-nN\log M},\qquad\forall n\ge0.
\end{align}

\noindent\textbf{Step I\!I.} Define the random event
\[\A_n:=\{\|\eta^*_n-\eta^*\|_{C([0,1];H)}\le\delta/2\}\mcap\left\{ \int_0^1\|\partial_t\eta^*_n(t)\|^2\ddd t\le  \CC_0 n\right\},\]
and the random integer 
\[n_*(\omega):=\inf\{n\ge 1| \omega\in \A_n\}.\]
Due to \eqref{B13} and \eqref{B15}, without loss of generality, we may choose $C_\delta,\kappa_\delta>0$ such that
\begin{align*}\PP\{n_*\ge n+1\}&\le \PP\left\{ \int_0^1\|\partial_t\eta^*_n(t)\|^2\ddd t> \CC_0 n\right\}+\PP\{\|\eta^*_n-\eta^*\|_{C([0,1];H)}>\delta/2\}\notag\\&\le C_\delta e^{-\kappa_\delta n},
\end{align*}
which implies 
\begin{align}\label{B16}
    \E e^{\frac{\kappa_\delta n_*}{2}}\le \ssum_{n=1}^\infty e^{\frac{\kappa_\delta n}{2}}\PP\{n_*\ge n\}\le \tilde C_\delta.
\end{align}
Define 
\[\eta^\delta(t):=\eta^*_{n_*}(t)+t[\eta^*(1)-\eta^*_{n_*}(1)].\]
By the above construction and the definition of $n_*$, one has
\[\eta^\delta(0)=0,\qquad\eta^\delta(1)=\eta^*(1),\]
and 
\begin{align*}
    \|\eta^*-\eta^\delta\|_{C([0,1];H)}\le 2\|\eta^*-\eta^*_{n_*}\|_{C([0,1];H)}\le \delta.
\end{align*}
On the other hand, notice that
\begin{align*}
    \int_0^1\|\partial_t\eta^\delta(t)\|^2\ddd t\le 2\|\eta^*-\eta^*_{n_*}\|^2_{C([0,1];H)}+2\int_0^1\|\partial_t\eta^*_{n_*}(t)\|^2\ddd t\le \frac{\delta^2}{2}+2\CC_0n_*.
\end{align*}
This, together with \eqref{B16}, implies \eqref{B11} with $c_\delta:=\frac{\kappa_\delta}{4\CC_0}$.
\end{proof}

\bibliographystyle{alpha}
\bibliography{reference}
\end{document}